\documentclass[reqno]{amsart}
\usepackage[dvipsnames]{xcolor}
\usepackage{amsmath,amssymb,amsthm,tikz-cd, todonotes}
\usepackage{hyperref}
\usepackage[noabbrev,capitalise,nameinlink]{cleveref}
\definecolor{darkcyan}{rgb}{0.0,0.55,0.55}
\hypersetup{
  hypertexnames=false,bookmarksnumbered=true,
  colorlinks=true,linkcolor=darkcyan,citecolor=darkcyan,urlcolor=black,
  pdftitle={Homology cobordism and the triangulation problem},
  pdfsubject={Triangulation and homology cobordism},
  pdfauthor={Jianfeng Lin, Yutao Liu, Yunze Lu, XiaoLin Danny Shi, and Zhouli Xu}}

\numberwithin{equation}{section}
\newtheorem{thm}{Theorem}[section]
\newtheorem{lem}[thm]{Lemma}
\newtheorem{prop}[thm]{Proposition}
\newtheorem{df}[thm]{Definition}
\newtheorem{rmk}[thm]{Remark}
\newtheorem{exam}[thm]{Example}
\newtheorem{cor}[thm]{Corollary}
\newtheorem{maintheorem}{Theorem}

\theoremstyle{definition}
\newtheorem*{question}{Question}
\theoremstyle{plain}
\crefname{maintheorem}{Theorem}{Theorems}
\Crefname{maintheorem}{Theorem}{Theorems}
\crefname{cor}{Corollary}{Corollaries}
\Crefname{cor}{Corollary}{Corollaries}
\crefname{thm}{Theorem}{Theorems}
\Crefname{thm}{Theorem}{Theorems}
\crefname{lem}{Lemma}{Lemmas}
\Crefname{lem}{Lemma}{Lemmas}
\crefname{prop}{Proposition}{Propositions}
\Crefname{prop}{Proposition}{Propositions}
\crefname{rmk}{Remark}{Remarks}
\Crefname{rmk}{Remark}{Remarks}
\crefname{exam}{Example}{Examples}
\Crefname{exam}{Example}{Examples}
\crefname{df}{Definition}{Definitions}
\Crefname{df}{Definition}{Definitions}

\newcounter{outlinestep}
\crefname{outlinestep}{Step}{Steps}
\newcommand{\outlinestep}[1]{\smallskip\noindent\refstepcounter{outlinestep}\textbf{Step \theoutlinestep. #1}}

\newcommand{\Q}{\mathbb{Q}}
\newcommand{\R}{\mathbb{R}}
\newcommand{\F}{\mathbb{F}}
\newcommand{\Z}{\mathbb{Z}}
\newcommand{\Ftwo}{\mathbb{F}_2}
\newcommand{\Hom}{\operatorname{Hom}}
\newcommand{\HH}{\mathbb H}
\newcommand{\Pin}{\mathrm{Pin}(2)}
\newcommand{\KU}{KU}
\newcommand{\SWF}{\mathrm{SWF}}
\DeclareMathOperator{\im}{im}
\DeclareMathOperator{\cofib}{cofib}
\DeclareMathOperator{\coev}{coev}
\DeclareMathOperator{\id}{id}

\title[Homology cobordism and the triangulation problem]{Homology cobordism and\\the triangulation problem}

\author[J. Lin]{Jianfeng Lin}
\address{Yau Mathematical Sciences Center, Tsinghua University, Beijing 100084, China}
\email{linjian5477@mail.tsinghua.edu.cn}

\author[Y. Liu]{Yutao Liu}
\address{Yau Mathematical Sciences Center, Tsinghua University, Beijing 100084, China}
\email{yutaoliu492@tsinghua.edu.cn}

\author[Y. Lu]{Yunze Lu}
\address{School of Mathematical Sciences, Zhejiang University, Hangzhou, Zhejiang 310058, China}
\email{luyunze@zju.edu.cn}

\author[X. D. Shi]{XiaoLin Danny Shi}
\address{Department of Mathematics, University of Washington, Seattle, WA 98195, USA}
\email{dannyshixl@gmail.com}

\author[Z. Xu]{Zhouli Xu}
\address{Department of Mathematics, UCLA, Los Angeles, CA 90095-1555, USA}
\email{xuzhouli@ucla.edu}

\begin{document}

\begin{abstract}
In this paper, we prove that every spin rational homology three-sphere with nonzero Rokhlin invariant has infinite order in the spin homology cobordism group, refining the work by Manolescu. As a consequence, we show that a closed topological manifold $M$ of dimension at least five admits a triangulation if and only if the class $\beta_{\mathbb{Z}}(\Delta(M)) \in H^5(M; \Z)$ is $0$. Here, $\Delta(M)$ is the Kirby-Siebenmann invariant and $\beta_{\mathbb{Z}}:H^{4}(M;\F_2)\to H^{5}(M;\Z)$ is the integral Bockstein homomorphism.  The same criterion holds for compact manifolds with boundary in dimensions at least six. 

Our proof uses Manolescu's framework of $\Pin$-equivariant Floer homotopy theory. We reduce the problem to a divisibility theorem for smash powers of $\Pin$-spectra. Using $S^1$-equivariant $K$-theory with mod~$2$ coefficients, we construct an integer-valued invariant that is additive under smash products. The key step is a comparison of a spectrum with its Spanier--Whitehead dual using an enhanced Bott periodicity theorem for the Tate cohomology of its equivariant $K$-groups.
\end{abstract}

\maketitle

\section{Introduction}\label{sec:introduction}

\subsection{The triangulation problem}\label{subsec:triangulation}

The triangulation conjecture asks whether every topological manifold is homeomorphic to the geometric realization of a simplicial complex. The work of Rad\'o~\cite{Rado} and Moise~\cite{Moise} gives an affirmative answer in dimensions at most three, while the work of Casson~\cite{Casson} and Freedman~\cite{Freedman} gives a negative answer in dimension four. Manolescu settled the remaining cases by showing that for every $n\geq 5$, there exists a topological $n$-manifold that admits no simplicial triangulation~\cite{Man16}.

Manolescu's theorem raises two further questions about individual manifolds. 

\begin{question}
\leavevmode
\settowidth{\leftmargini}{(1)\hspace{\labelsep}}
\begin{enumerate}
\item (Existence) When does a topological manifold $M$ of dimension at least five admit a simplicial triangulation?
\item (Classification) If it does, how can we classify all such triangulations up to simplicial concordance?
\end{enumerate}
\end{question}

Let $\Delta(M)\in H^4(M;\F_2)$ denote the Kirby--Siebenmann class of $M$, and let
\[
  \beta_{\Z}\colon H^*(M;\F_2)\longrightarrow H^{*+1}(M;\Z)
\]
be the integral Bockstein homomorphism. Our first theorem gives a criterion for the existence of a triangulation.

\begin{maintheorem}\label{thm:triangulation}
Let $M$ be a compact topological manifold of dimension at least five. If $\dim M=5$, assume in addition that $\partial M=\varnothing$. Then $M$ admits a simplicial triangulation if and only if $\beta_{\Z}(\Delta(M))=0$.
\end{maintheorem}

By the work of Galewski--Stern and Matumoto~\cite{GS80,Mat78}, $M$ is triangulable if $\beta_{\Z}(\Delta(M))=0$. In this paper, we prove the converse.

For the classification question, we restrict attention to triangulations arising from piecewise linear (PL) structures. Two triangulations $T_0$ and $T_1$ of $M$ are \emph{simplicially concordant} if there is a simplicial triangulation of $M\times[0,1]$ whose restriction to $M\times\{i\}$ is $T_i$ for $i=0,1$.

We call two PL structures $P_0$ and $P_1$ on $M$ \emph{simplicially concordant} if triangulations $T_0$ and $T_1$ compatible with $P_0$ and $P_1$, respectively, are simplicially concordant. Although both end triangulations are combinatorial, we do not require the triangulation of the cylinder to be combinatorial.

Suppose that $M$ is closed, has dimension at least five, and admits a PL structure. By Kirby--Siebenmann theory~\cite[Classification Theorem~5.4]{KS77}, the isotopy classes of PL structures on $M$ form a torsor for $H^3(M;\F_2)$. We write $a(P_0,P_1)\in H^3(M;\F_2)$ for the difference class of $P_0$ and $P_1$.

\begin{maintheorem}\label{thm:concordance}
Let $P_0$ and $P_1$ be PL structures on a closed topological manifold $M$ of dimension at least five. Then $P_0$ and $P_1$ are simplicially concordant if and only if $\beta_{\Z}(a(P_0,P_1))=0$. Consequently, the simplicial concordance classes of PL structures on $M$ form a torsor for
\[
  H^4(M;\Z)[2]=\{x\in H^4(M;\Z)\mid 2x=0\}.
\]
\end{maintheorem}

\subsection{Connection with the homology cobordism group}\label{subsec:homology-cobordism}

By the Bockstein exact sequence, the condition in \cref{thm:triangulation} is that $\Delta(M)$ lift to $H^4(M;\Z)$. Similarly, the condition in \cref{thm:concordance} is that $a(P_0,P_1)$ lift to $H^3(M;\Z)$. The work of Galewski--Stern and Matumoto~\cite{GS80,Mat78} reduces both questions to lifting the same classes to cohomology with coefficients in the integral homology cobordism group.

The homomorphism on coefficients is given by the Rokhlin invariant. For a closed oriented spin three-manifold $(Y,\mathfrak{s})$, it is defined by
\[
  \mu(Y,\mathfrak{s})=\frac{\sigma(X)}{8}\pmod{2}\in\Q/2\Z,
\]
where $(X,\mathfrak{s}_X)$ is any smooth compact spin four-manifold whose oriented spin boundary is $(Y,\mathfrak{s})$.

Two spin rational homology three-spheres $(Y_0,\mathfrak{s}_0)$ and $(Y_1,\mathfrak{s}_1)$ are \emph{spin rational homology cobordant} if there is a smooth compact spin cobordism $(W,\mathfrak{t})$ between them such that each inclusion $Y_i\hookrightarrow W$ induces an isomorphism on rational homology. The resulting cobordism classes form an abelian group $\Theta^3_{\Q,\mathrm{spin}}$ under connected sum, with inverses given by orientation reversal.

Similarly, let $\Theta^3_{\Z}$ denote the smooth integral homology cobordism group of oriented integral homology three-spheres. Each integral homology three-sphere has a unique spin structure, and every integral homology cobordism between such spheres is spin. This gives a natural homomorphism $\Theta^3_{\Z}\to\Theta^3_{\Q,\mathrm{spin}}$. The Rokhlin invariant induces homomorphisms
\[
  \begin{aligned}
    \mu_{\Q}\colon \Theta^{3}_{\Q,\mathrm{spin}} &\longrightarrow \Q/2\Z,\\
    \mu\colon \Theta^3_{\Z} &\longrightarrow \Z/2.
  \end{aligned}
\]
Here $\mu_{\Q}([(Y,\mathfrak{s})])=\mu(Y,\mathfrak{s})$. For an integral homology sphere, this value lies in the subgroup $\Z/2\subset\Q/2\Z$ and equals $\mu([Y])$.

Let $M$ be a compact topological manifold of dimension at least five, with empty boundary if $\dim M=5$. Galewski--Stern and Matumoto~\cite{GS80,Mat78} identified the obstruction to triangulating $M$ as a class in $H^5(M;\ker\mu)$. When this class vanishes, the simplicial concordance classes of all triangulations of $M$ form a torsor for $H^4(M;\ker\mu)$. We recall the precise statement in \cref{thm:gsm-obstruction}.

In particular, their work shows that nontriangulable topological manifolds exist in every dimension at least five if and only if $\Theta^3_{\Z}$ contains no element of order two with Rokhlin invariant one (see~\cite{Man18}). Manolescu~\cite{Man16} proved that no such element exists.

For a given manifold $M$, the complexity of $\Theta^3_{\Z}$ makes it difficult to compute the Galewski--Stern--Matumoto obstruction directly. For example, Dai, Hom, Stoffregen, and Truong~\cite{DHST23} showed that $\Theta^3_{\Z}$ contains a direct summand isomorphic to $\Z^{\infty}$.

For the proofs of \cref{thm:triangulation} and \cref{thm:concordance}, it suffices to show that $\mu$ vanishes on the torsion subgroup of $\Theta^3_{\Z}$. We prove the following stronger result for spin rational homology three-spheres, which answers Problem 3.69 (c) in the K3 problem list ~\cite{BKR26}.
For related work, see~\cite{Sav02,LRS18,DS19}.

\begin{maintheorem}\label{thm:rokhlin}
Let $(Y,\mathfrak{s})$ be a spin rational homology three-sphere. If $\mu(Y,\mathfrak{s})\neq 0$, then $[(Y,\mathfrak{s})]$ has infinite order in $\Theta^{3}_{\Q,\mathrm{spin}}$.
\end{maintheorem}

\subsection{The divisibility problem for \texorpdfstring{$\Pin$}{Pin(2)}-spectra}\label{subsec:divisibility}

We now turn to the proof of \cref{thm:rokhlin}. For a spin rational homology three-sphere $(Y,\mathfrak{s})$, Manolescu defined the $\Pin$-equivariant Seiberg--Witten Floer stable homotopy type $\SWF(Y,\mathfrak{s})$, where
\[
  \Pin=S^1\cup jS^1\subset\operatorname{Sp}(1),\hspace{0.3in} j^2=-1,\hspace{0.15in} juj^{-1}=u^{-1}\ (u\in S^1).
\]
Manolescu proved his homology cobordism theorem by studying the $\Pin$-equivariant Borel homology of $\SWF(Y,\mathfrak{s})$~\cite{Man16}. For a Morse--Bott approach, see the work of Lin~\cite{Lin18}. We study the equivariant stable homotopy type itself and reduce \cref{thm:rokhlin} to a divisibility problem for $\Pin$-spectra.

Let $\widetilde{\R}$ denote the one-dimensional real $\Pin$-representation on which $S^1$ acts trivially and $j$ acts by $-1$. Let $\HH$ denote the quaternionic representation on which $\Pin$ acts by left multiplication. We give $\HH$ the complex structure defined by right multiplication by $i$. For a real $\Pin$-representation $V$, we write $S^V$ for its one-point compactification and also for the suspension spectrum of this space. In the stable category, we extend this notation to virtual representations.

\begin{df}\label[df]{df:pin-swf} \rm
A finite genuine $\Pin$-spectrum $X$ is \emph{of $\SWF$ type} if it admits a finite $\Pin$-cell filtration with one fixed cell $S^0$ and all other cells free.
\end{df}

The fixed cell may occur anywhere in the filtration. Each free cell has the form $\Sigma^k \Pin_+$ for some $k\in\Z$. Since geometric $S^1$-fixed points kill the free cells, $\Phi^{S^1}X\simeq S^0$ as $\Pin/S^1$-spectra.

\begin{df}\label[df]{df:pin-local} \rm
A $\Pin$-equivariant stable map $f\colon X\to Y$ between $\Pin$-spectra of $\SWF$ type is \emph{local} if it induces an equivalence of $\Pin/S^1$-spectra
\[
  \Phi^{S^1}f\colon\Phi^{S^1}X\xrightarrow{\simeq}\Phi^{S^1}Y.
\]
We write $X\sim_{\mathrm{loc}}Y$ and say that $X$ and $Y$ are \emph{locally equivalent} if there are local maps in both directions.
\end{df}

\begin{maintheorem}\label{thm:divisibility}
Let $X$ be a $\Pin$-spectrum of $\SWF$ type, and let $n,m\in\Z$ with $n\geq 2$. If $X^{\wedge n}$ is locally equivalent to $S^{m\HH}$, then $n$ divides $m$.
\end{maintheorem}

In \cref{sec:local-equivalence}, we deduce \cref{thm:rokhlin} from \cref{thm:divisibility}.

We will now give an outline of the proof of \cref{thm:divisibility}.

\outlinestep{The $d$-invariant} (\cref{sec:d-invariant}). We restrict the action on $X$ to $S^1$ and use genuine $S^1$-equivariant complex $K$-theory with mod~$2$ coefficients. Let $z$ be the weight-one character of $S^1$ and let $t=1-z$. Since inverting $t$ kills the $(\KU_{S^1}/2)$-cohomology of the free cells, we obtain a map
\[
  L_X\colon(\KU_{S^1}/2)^0(X)\longrightarrow \Ftwo[z^{\pm1},t^{-1}]
\]
that plays the role of restriction to the fixed cell (\cref{df:map-lx}). We define the $d$-invariant of $X$ to be the unique integer $d_X$ such that
\[
  \im(L_X)=t^{d_X}\Ftwo[z^{\pm1}].
\]
We show that $d_X$ is invariant under local equivalence and that $d_{S^{m\HH}}=2m$.

\outlinestep{Reduction to parity} (\cref{sec:duality-and-additivity}). We prove duality and additivity for the $d$-invariant. By additivity (\cref{thm:additivity}), the hypothesis of \cref{thm:divisibility} gives
\[
  nd_X=d_{X^{\wedge n}}=d_{S^{m\HH}}=2m.
\]
It remains to show that $d_X$ is even. The $S^1$-action alone does not suffice, since $(S^{\mathbb C})^{\wedge 2}\simeq S^\HH$ as $S^1$-spectra but $d_{S^{\mathbb C}}=1$.

\outlinestep{Comparing $X$ and its dual}\label{step:compare-dual} (\cref{sec:swf-types}). We now use the action of $j\in\Pin$ on $(\KU_{S^1}/2)^0(X)$. Since $j$ sends $z$ to $z^{-1}$, we have $j(t)=z^{-1}t$. It follows that the involution
\[
  F_X(x)=z^{d_X}jx
\]
preserves the set of lifts of $t^{d_X}$ under $L_X$. We say that $X$ is \emph{type-$P$} if $t^{d_X}$ admits a \emph{fixed lift}, i.e., a class $x\in(\KU_{S^1}/2)^0(X)$ such that
\[
  L_X(x)=t^{d_X},\hspace{0.3in} F_X(x)=x.
\]
Otherwise, we say that $X$ is \emph{type-$Q$}.

Let $DX$ denote the Spanier--Whitehead dual of $X$. We show that $X$ and $DX$ have the same type under the hypothesis of \cref{thm:divisibility} (\cref{cor:same-type}). Since $X\wedge DX\sim_{\mathrm{loc}}S^0$, the local equivalence $X^{\wedge n}\sim_{\mathrm{loc}}S^{m\HH}$ gives
\[
  DX\sim_{\mathrm{loc}}X^{\wedge(n-1)}\wedge S^{-m\HH}.
\]
If $X$ is type-$P$, then so is $DX$, since fixed lifts are preserved under smash products, quaternionic suspensions, and local equivalence. Applying the same argument to $DX$ gives the converse.

\outlinestep{Ruling out odd $d_X$} (\cref{sec:swf-types} and \cref{sec:parity}). We show that if $d_X$ is odd, then $X$ and $DX$ have opposite types (\cref{prop:opposite-types}). We compare the dimensions of the Tate cohomology of $F_X$ on $(\KU_{S^1}/2)^0(X)$ and on $\ker(L_X)$. By \cref{lem:tate-invariant}, the first dimension exceeds the second by one if $X$ is type-$P$ and is smaller by one if $X$ is type-$Q$. When $d_X$ is odd, the odd-character parity theorem (\cref{thm:odd-character-parity}) and duality on torsion (\cref{lem:torsion-duality}) show that passing from $X$ to $DX$ interchanges these two dimensions.

By \cref{step:compare-dual}, $d_X$ must be even. Since $nd_X=2m$, we conclude that $n\mid m$.

\subsection{Organization of the paper}
In \cref{sec:local-equivalence}, we use Seiberg--Witten Floer homotopy theory to deduce \cref{thm:rokhlin} from \cref{thm:divisibility}. We then apply \cref{thm:rokhlin} to the Galewski--Stern--Matumoto obstruction to prove \cref{thm:triangulation} and \cref{thm:concordance}.

In \cref{sec:d-invariant}, we define the $d$-invariant $d_X$ for $S^1$-spectra $X$ of $\SWF$ type and prove its basic properties. In \cref{sec:duality-and-additivity}, we prove the duality and additivity for the $d$-invariant. We use the $\Pin$-action to distinguish type-$P$ and type-$Q$ spectra in \cref{sec:swf-types} and prove \cref{thm:divisibility}. A major technical step of the proof is the odd-character parity theorem (\cref{thm:odd-character-parity}). We prove this theorem in \cref{sec:parity} by comparing the cellular and Thom exact sequences.

\subsection*{Statement on the use of AI}
Between 2020 and 2024, when the first, third, and fifth authors were at the University of California, San Diego, we developed the following strategy for proving \cref{thm:divisibility}, along with various other strategies. Our starting point was to use a suitable $S^1$-equivariant generalized cohomology theory $E$ to construct a Fr{\o}yshov-type invariant $d_X(E)$ that is additive under smash products. We considered several choices of $E$, including equivariant $K$-theory and higher-height Morava $K$-theories.

For spectra $X$ with odd $d_X(E)$, the next step was to distinguish two types, which we now call type-$P$ and type-$Q$, by studying the fixed points of a suitable twist of the residual $j$-action on the $E$-cohomology of $X$. Under the hypothesis of \cref{thm:divisibility}, $X$ and its Spanier--Whitehead dual $DX$ must have the same type. It therefore remained to show that Spanier--Whitehead duality interchanges the two types whenever $d_X(E)$ is odd.

During the later stages of this project, we used AI to help confirm that our approach to the parity problem works for $S^1$-equivariant complex $K$-theory with mod~$2$ coefficients and to complete the final step of the proof. We also used AI to locate references, improve the exposition, and check the manuscript for mathematical and typographical errors.

The authors take full responsibility for the mathematical content of this paper.

\subsection*{Acknowledgments}
We are especially grateful to Ciprian~Manolescu, whose work on the triangulation problem motivated this paper. We also thank John~Greenlees, Mike~Hill, Sri~Iyengar, Igor~Kriz, Sophie~Kriz, Peter~May, Rapha\"el~Rouquier, and Matt~Stoffregen for helpful conversations.

The first author was partially supported by National Key R\&D Program of China
2025YFA1017500 and NSFC grant 12271281. The fourth author was partially supported by NSF grant DMS-2404828 and NSF CAREER grant DMS-2541934. The fifth author was partially supported by NSF grant DMS-2506247.

\section{From homology cobordism classes to local equivalence classes}\label{sec:local-equivalence}

In this section, we first prove \Cref{thm:rokhlin} assuming \Cref{thm:divisibility}. We then use \mbox{\Cref{thm:rokhlin}} to prove \Cref{thm:triangulation} and \Cref{thm:concordance}.

\subsection{Local equivalence and the Rokhlin invariant}

Let $G=\Pin$ and let $(Y,\mathfrak{s})$ be a spin rational homology three-sphere. To apply \Cref{thm:divisibility}, we separate the formal quaternionic grading shift in $\SWF(Y,\mathfrak{s})$ from the underlying $G$-spectrum. We begin by recalling the notion of local equivalence for $\SWF$ triples~\cite{Man14,Sto20}.

\begin{df}[\cite{Man14}]\label[df]{df:swf-level} \rm
A finite based $G$-CW complex $W$ is \emph{of $\SWF$ type at level $b$}, where $b\geq 0$, if $W^{S^1}$ is $G$-equivariantly homotopy equivalent to $S^{b\widetilde{\R}}$ and $G$ acts freely on $W\setminus W^{S^1}$.
\end{df}

For such a space $W$, the spectrum
\[
  S^{-b\widetilde{\R}}\wedge\Sigma^\infty W
\]
is of $\SWF$ type. This is because if we filter $W$ starting with $W^{S^1}$, all the successive quotients are free cells. Desuspending by $b\widetilde{\R}$ takes the fixed sphere to $S^0$ and shifts the free cells by $-b$.

Smash products and Spanier--Whitehead duals of $\Pin$-spectra of $\SWF$ type are also of $\SWF$ type. For the product, the two fixed cells give one fixed cell, and every other product of cells are free cells. Dualizing reverses the filtration and preserves the fixed cell $S^0$. Since $\dim G=1$, the Wirthm\"uller isomorphism shows that $D(\Sigma^k G_+)\simeq\Sigma^{-k-1}G_+$, and so we get free cells after dualizing.  

The cofiber sequence $S(\HH)_+\to S^0\to S^\HH$ shows that $S^\HH$ is a spectrum of $\SWF$ type. Therefore
\[
  S^{-b\widetilde{\R}}\wedge S^{c\HH}\wedge\Sigma^\infty W
\]
is also of $\SWF$ type for every $c\in\Z$.

\begin{df}\label{def:swf-triples} \rm
An \emph{$\SWF$ triple} is a triple $(W,r,s)$, where $W$ is a finite based $G$-CW complex of $\SWF$ type, $r\in\Z$, and $s\in\Q$.
\end{df}

Formally, the triple represents the desuspension
\[
  S^{-r\widetilde{\R}}\wedge S^{-s\HH}\wedge\Sigma^\infty W.
\]
When $s$ is not an integer, the factor $S^{-s\HH}$ records a formal grading shift. The \emph{level} of $(W,r,s)$ is the level of $W$ minus $r$. In particular, a triple of level 0 with $s\in\Z$ represents a $\Pin$-spectrum of $\SWF$ type.

Let $(W_0,r_0,s_0)$ and $(W_1,r_1,s_1)$ be two $\SWF$ triples. If $s_0-s_1\notin\Z$, then there is no local map between the two triples. If $s_0-s_1\in\Z$, a \emph{local map} from the first triple to the second is represented by a $G$-equivariant map
\[S^{k\R+(m-r_0)\widetilde{\R}+(n-s_0)\HH}\wedge W_0\longrightarrow S^{k\R+(m-r_1)\widetilde{\R}+(n-s_1)\HH}\wedge W_1\]
that induces a $G/S^1$-equivariant equivalence after taking $S^1$-fixed points. Here, $k,m\in\Z$ and $n\in\Q$ are chosen so that $k$, $m-r_0$, $n-s_0$, $m-r_1$, and $n-s_1$ are all non-negative integers. Two triples are called \emph{locally equivalent} if there are local maps in both directions. They are called \emph{stably homotopy equivalent} if the $G$-equivariant map above is a $G$-homotopy equivalence.

Let $\mathfrak{LE}$ denote the set of local equivalence classes of $\SWF$ triples of level zero. The sum of two classes in $\mathfrak{LE}$ is given by the smash product
\[
  [(W_0,r_0,s_0)]+[(W_1,r_1,s_1)]=[(W_0\wedge W_1,r_0+r_1,s_0+s_1)].
\]
The identity element is the class $[(S^0,0,0)]$.

Manolescu's construction starts with a finite-dimensional approximation to the Chern--Simons--Dirac flow on a $G$-representation. Its Conley index is a finite $G$-CW complex $W$ of $\SWF$ type. The suspension data and an index correction involving eta invariants produces an $\SWF$ triple $(W,r,s)$ of level zero.

We will now relate $s$ to the Rokhlin invariant. Let $Z$ be a smooth compact spin four-manifold with spin boundary $(Y,\mathfrak{s})$. We extend the metric used in the finite-dimensional approximation on $Y$ to a metric on $Z$ that is a product near the boundary. By \cite{Man14}, the quaternionic grading shift $s$ satisfies
\[
  s\equiv \frac{1}{2}\operatorname{ind}_{\mathbb C}D_Z^+ + \frac{\sigma(Z)}{16}\pmod{\Z}.
\]
Here, $D_Z^+$ is the spin Dirac operator with Atiyah--Patodi--Singer boundary conditions. The quaternionic structures on the spinor bundles preserve these boundary conditions, and so the kernel and cokernel of $D_Z^+$ are quaternionic vector spaces. It follows that $\operatorname{ind}_{\mathbb C}D_Z^+$ is even. By the definition of the Rokhlin invariant, we obtain
\[
  s\equiv \frac{\sigma(Z)}{16} \equiv \frac{\mu(Y,\mathfrak{s})}{2}\pmod{\Z}.
\]

We will use the following three properties of the Floer stable homotopy type.

\begin{enumerate}
\item The stable homotopy equivalence class of $(W,r,s)$ is independent of the auxiliary choices. We denote the resulting invariant by $\SWF(Y,\mathfrak{s})$~\cite{Man14,Man16}.
\item If two spin rational homology three-spheres are spin rational homology cobordant, then their $\SWF$ triples are locally equivalent~\cite{Man14,Sto20}.
\item For spin rational homology three-spheres $(Y_0,\mathfrak{s}_0)$ and $(Y_1,\mathfrak{s}_1)$,
\[
  \SWF(Y_0\mathbin{\#}Y_1,\mathfrak{s}_0\mathbin{\#}\mathfrak{s}_1)\sim_{\mathrm{loc}}\SWF(Y_0,\mathfrak{s}_0)\wedge\SWF(Y_1,\mathfrak{s}_1).
\]
One way to see the local equivalence is to attach a one-handle to $(Y_0\sqcup Y_1)\times I$ and use the relative Bauer--Furuta maps for the resulting cobordism and its reverse. Dai, Sasahira, and Stoffregen~\cite{DSS26} prove the stronger statement that the two sides are stably homotopy equivalent.
\end{enumerate}

It follows that the map
\[
  \Theta^3_{\Q,\mathrm{spin}}\longrightarrow\mathfrak{LE},\hspace{0.3in} [(Y,\mathfrak{s})]\longmapsto [\SWF(Y,\mathfrak{s})]
\]
takes connected sums to smash products. It sends the identity to the class of $(S^0,0,0)$, since this triple represents $\SWF(S^3)$~\cite{Man14}.

\begin{proof}[Proof of Theorem~\ref{thm:rokhlin} assuming Theorem~\ref{thm:divisibility}]
Suppose that $[(Y,\mathfrak{s})]$ is a torsion element of $\Theta^3_{\Q,\mathrm{spin}}$. Choose $n\geq 2$ such that $n[(Y,\mathfrak{s})]=0$. Let $(W,r,s)$ represent $\SWF(Y,\mathfrak{s})$, so that $W$ has level $r$. Since $s\equiv\mu(Y,\mathfrak{s})/2\pmod{\Z}$, it suffices to show that $s$ is an integer.

By the connected sum formula and homology cobordism invariance, we have a local equivalence of triples
\[
  (W^{\wedge n},nr,ns)\sim_{\mathrm{loc}}(S^0,0,0).
\]
By the definition of a local map between triples, the difference $ns$ of the quaternionic shifts is an integer. It remains to show that $n$ divides $ns$.

Omitting the formal quaternionic shift, let
\[
  X=S^{-r\widetilde{\R}}\wedge\Sigma^\infty W.
\]
Since $W$ has level $r$, $X$ is a $\Pin$-spectrum of $\SWF$ type. The triple $(W^{\wedge n},nr,ns)$ represents $S^{-ns\HH}\wedge X^{\wedge n}$.

Choose maps of based $G$-spaces representing the local maps in both directions. Passing to suspension spectra and desuspending by the common representation gives $\Pin$-equivariant stable maps
\[
  S^{-ns\HH}\wedge X^{\wedge n}\longrightarrow S^0\longrightarrow S^{-ns\HH}\wedge X^{\wedge n}.
\]
The maps of spaces induce $G/S^1$-equivariant homotopy equivalences on $S^1$-fixed points, so the stable maps induce equivalences on geometric $S^1$-fixed points. Smashing both maps with $S^{ns\HH}$ gives
\[
  X^{\wedge n}\sim_{\mathrm{loc}} S^{ns\HH}.
\]
Applying \Cref{thm:divisibility} with $m=ns$ gives $n\mid ns$. It follows that $s\in\Z$ and therefore $\mu(Y,\mathfrak{s})=0$.
\end{proof}

\subsection{The triangulation obstruction}

We now turn to the proofs of \Cref{thm:triangulation} and \Cref{thm:concordance}. Consider the short exact sequence
\[
  0\longrightarrow\ker\mu\longrightarrow\Theta^3_{\Z}\xrightarrow{\ \mu\ }\Z/2\longrightarrow 0,
\]
and let
\[
  \beta_{\mu}\colon H^q(M;\Z/2)\longrightarrow H^{q+1}(M;\ker\mu)
\]
be its associated connecting homomorphism.

\begin{thm}[Galewski--Stern and Matumoto~\cite{GS80,Mat78}]\label{thm:gsm-obstruction}
Let $M$ be a compact topological manifold of dimension at least five, with $\partial M=\varnothing$ if $\dim M=5$. Then $M$ admits a simplicial triangulation if and only if
\[
  \beta_{\mu}(\Delta(M))=0.
\]
When this obstruction vanishes, the concordance classes of simplicial triangulations of $M$ form a torsor for $H^4(M;\ker\mu)$.
\end{thm}

To prove \Cref{thm:triangulation}, we need to compare $\beta_\mu$ and $\beta_{\Z}$ on the Kirby--Siebenmann class $\Delta(M)$. For \Cref{thm:concordance}, we will make the same comparison on the difference class $a(P_0,P_1)$.

\begin{lem}\label[lem]{lem:bockstein-kernels}
Let $M$ be a compact topological manifold. For every $q\geq 0$, we have
\[
  \ker(\beta_{\Z})\subseteq\ker(\beta_\mu)\subseteq H^q(M;\Z/2).
\]
Assume \Cref{thm:rokhlin}. If $M$ admits a finite triangulation, then $\ker(\beta_{\Z})=\ker(\beta_\mu)$.
\end{lem}

\begin{proof}
Let $\rho\colon\Z\to\Z/2$ denote reduction modulo two. By exactness, it suffices to compare the images of the two maps
\[
  H^q(M;\Z)\xrightarrow{\rho_*}H^q(M;\Z/2)\xleftarrow{\mu_*}H^q(M;\Theta^3_{\Z}).
\]
The image of $\rho_*$ is $\ker(\beta_{\Z})$, and the image of $\mu_*$ is $\ker(\beta_\mu)$.

Choose $x\in\Theta^3_{\Z}$ with $\mu(x)=1$, for instance, the class of the Poincar\'e homology sphere. The homomorphism $f\colon\Z\to\Theta^3_{\Z}$ defined by $f(1)=x$ satisfies $\mu\circ f=\rho$. It follows that $\rho_*=\mu_*\circ f_*$, which proves the inclusion.

For the reverse inclusion, assume \Cref{thm:rokhlin} and fix a finite triangulation of $M$. Let $a\in\ker(\beta_\mu)$ and choose $u\in H^q(M;\Theta^3_{\Z})$ with $\mu_*(u)=a$. Represent $u$ by a simplicial cocycle $c$. We only need to lift $\mu$ to $\Z$ on the subgroup $A\subseteq\Theta^3_{\Z}$ generated by the values of $c$ on the oriented $q$-simplices. There are only finitely many such simplices.

The natural homomorphism $\Theta^3_{\Z}\to\Theta^3_{\Q,\mathrm{spin}}$ sends torsion elements to torsion elements and preserves the Rokhlin invariant under the inclusion $\Z/2\hookrightarrow\Q/2\Z$. It follows from \Cref{thm:rokhlin} that $\mu$ vanishes on the torsion subgroup of $A$. This implies that the restriction $\mu|_A$ factors through $A/\operatorname{tors}(A)$. This quotient is free abelian. By lifting the images of a basis of this quotient to $\Z$, we get a homomorphism $\lambda\colon A\to\Z$ such that $\rho\circ\lambda=\mu|_A$. Since
\[
  \rho_*[\lambda\circ c]=[\mu\circ c]=\mu_*(u)=a,
\]
the integral cocycle $\lambda\circ c$ is a lift of $a$. \qedhere
\end{proof}

\begin{proof}[Proof of Theorem~\ref{thm:triangulation} assuming Theorem~\ref{thm:rokhlin}]
If $\beta_{\Z}(\Delta(M))=0$, then $\beta_\mu(\Delta(M))=0$ by \Cref{lem:bockstein-kernels}. By \Cref{thm:gsm-obstruction}, $M$ admits a simplicial triangulation. Conversely, if $M$ admits a simplicial triangulation, then $\beta_\mu(\Delta(M))=0$ by \Cref{thm:gsm-obstruction}. Since $M$ is compact, the triangulation is finite. The equality in \Cref{lem:bockstein-kernels} gives $\beta_{\Z}(\Delta(M))=0$.
\end{proof}

\begin{proof}[Proof of Theorem~\ref{thm:concordance} assuming Theorem~\ref{thm:rokhlin}]
Choose triangulations $T_0$ and $T_1$ compatible with $P_0$ and $P_1$, respectively. Let $a=a(P_0,P_1)$. To determine whether $T_0$ and $T_1$ are simplicially concordant, consider the relative Kirby--Siebenmann class of $M\times I$ with the given PL structures on $M\times\partial I$. Under the suspension isomorphism
\[
  H^4(M\times I,M\times\partial I;\F_2)\cong H^3(M;\F_2),
\]
this class corresponds to $a$. By the relative Galewski--Stern--Matumoto obstruction theory~\cite{GS80,Mat78}, the obstruction to extending $T_0$ and $T_1$ is the image of this relative class under $\beta_\mu$. Under the corresponding suspension isomorphism in degree five, this obstruction becomes
\[
  \beta_{\mu}(a)\in H^4(M;\ker\mu).
\]
See also~\cite{Randall02}. Since $M$ has a finite PL triangulation, we can apply \Cref{lem:bockstein-kernels} in degree three. It follows that $P_0$ and $P_1$ are simplicially concordant if and only if $\beta_{\Z}(a)=0$.

The isotopy classes of PL structures form a torsor for $H^3(M;\Z/2)$. Two such classes give the same simplicial concordance class precisely when their difference lies in $\ker(\beta_{\Z})=\rho_*H^3(M;\Z)$, where $\rho$ denotes reduction modulo two. The concordance classes therefore form a torsor for the quotient. The integral Bockstein induces an isomorphism
\[
  H^3(M;\Z/2)\big/\rho_*H^3(M;\Z)\xrightarrow{\ \cong\ } H^4(M;\Z)[2].\qedhere
\]
\end{proof}

\section{\texorpdfstring{The $d$-invariant $d_X$}{The d-invariant}}\label{sec:d-invariant}

In this section, we will use genuine $S^1$-equivariant complex $K$-theory modulo two, $\KU_{S^1}/2$, to define an integer-valued invariant $d_X$ for every $S^1$-spectrum $X$ of $\SWF$ type. We will also show that if there is a local $S^1$-map $f\colon X\to Y$, then $d_X\leq d_Y$, and that $d_{S^{m\HH}}=2m$ for every $m \in \mathbb{Z}$.

\begin{df}\label[df]{df:circle-swf} \rm
A finite $S^1$-spectrum $X$ is \emph{of $\SWF$ type} if it admits a finite $S^1$-cell filtration with one fixed cell $S^0$ and all other cells free. 

If $X$ and $Y$ are both of $\SWF$-type, an $S^1$-equivariant map $f\colon X\to Y$ is \emph{local} if after taking $S^1$-geometric fixed points, the map $\Phi^{S^1}f\colon\Phi^{S^1}X\to\Phi^{S^1}Y$ is an equivalence of nonequivariant spectra. $X$ and $Y$ are \emph{locally equivalent} if there are local maps in both directions.
\end{df}

Smash products and Spanier--Whitehead duals of $S^1$-spectra of $\SWF$ type are again of $\SWF$ type. Since $\Pin=S^1\cup jS^1$, each free $\Pin$-cell restricts to a wedge of two free $S^1$-cells. Therefore a $\Pin$-spectrum of $\SWF$ type restricts to an $S^1$-spectrum of $\SWF$ type, and a local $\Pin$-map restricts to a local $S^1$-map. 

\subsection{\texorpdfstring{The map $L_X$ and the $d$-invariant $d_X$}{The map L\_X and the d-invariant d\_X}}

Let $X$ be an $S^1$-spectrum of $\SWF$ type. By \Cref{df:circle-swf}, $X$ admits a finite $S^1$-cell filtration
\[
  *=X_0\longrightarrow X_1\longrightarrow\cdots\longrightarrow X_N=X,
\]
where the fixed cell $S^0$ appears as a quotient $X_k/X_{k-1}\simeq S^0$ for some $1\leq k\leq N$ and $X_i/X_{i-1}$ is a free $S^1$-cell for $i\neq k$.

We take $ES^1$ to be the restriction of $E\Pin$ to $S^1$. The cofiber $\widetilde ES^1$ of the collapse map $ES^1_+\to S^0$ is then the restriction of $\widetilde E\Pin$. Smashing with $\widetilde ES^1$ kills all the free cells. In particular, it kills both $X_{k-1}$ and $X/X_k$. The quotient map and the inclusion map in
\[
  S^0\longleftarrow X_k\longrightarrow X
\]
both become equivalences after smashing with $\widetilde ES^1$.
\[
  \widetilde ES^1\xleftarrow{\simeq}\widetilde ES^1\wedge X_k\xrightarrow{\simeq}\widetilde ES^1\wedge X.
\]
Taking the inverse of the left equivalence and composing it with the right equivalence gives an $S^1$-equivalence
\begin{equation}\label{eq:trivialization}
  \alpha_X\colon\widetilde ES^1\xrightarrow{\simeq} \widetilde ES^1\wedge X .
\end{equation}

For a compact Lie group $\Gamma$, let $\KU_\Gamma$ be the genuine $\Gamma$-equivariant complex $K$-theory spectrum localized at $2$. Let $\KU_\Gamma/2$ be the cofiber of multiplication by $2$ on $\KU_\Gamma$. We write $\KU$ for the underlying nonequivariant spectrum of $\KU_\Gamma$. The restriction of $\KU_{\Pin}$ to $S^1$ is $\KU_{S^1}$.

Let $R(\Gamma)$ be the complex representation ring of $\Gamma$ and let $\beta\in\pi_2^\Gamma\KU_\Gamma$ be the Bott element for the trivial complex line. By equivariant Bott periodicity \cite{Segal}, we have
\[
  \pi_*^\Gamma\KU_\Gamma=R(\Gamma)_{(2)}[\beta^{\pm1}].
\]
Since $R(\Gamma)$ is torsion-free as an abelian group, the cofiber sequence
\[
  \KU_\Gamma\xrightarrow{2}\KU_\Gamma\longrightarrow\KU_\Gamma/2 \longrightarrow\Sigma\KU_\Gamma
\]
shows that
\[
  \pi_*^\Gamma(\KU_\Gamma/2) = (R(\Gamma)/2)[\beta^{\pm1}]
\]
as a graded $\pi_*^\Gamma\KU_\Gamma$-module. Let $z$ denote the weight-one character of $S^1$. Since $R(S^1)=\Z[z^{\pm1}]$, we have
\[
  \begin{aligned}
    \pi_*^{S^1}\KU_{S^1} &=\Z_{(2)}[z^{\pm1},\beta^{\pm1}], \\
    \pi_*^{S^1}(\KU_{S^1}/2) &=\Ftwo[z^{\pm1},\beta^{\pm1}].
  \end{aligned}
\]

\begin{prop}\label[prop]{prop:ku-product}
For every compact Lie group $\Gamma$, the spectrum $\KU_\Gamma/2$ admits a unital $A_\infty$-algebra structure over $\KU_\Gamma$ with unit the cofiber map $\KU_\Gamma\to\KU_\Gamma/2$.
\end{prop}

\begin{proof}
The categorical fixed point spectrum $(\KU_\Gamma)^\Gamma$ is a nonequivariant $E_\infty$-ring spectrum \cite{MNN} with
\[
  \pi_*\bigl((\KU_\Gamma)^\Gamma\bigr)=\pi_*^\Gamma\KU_\Gamma=R(\Gamma)_{(2)}[\beta^{\pm1}].
\]
Since $|\beta|=2$, this ring is concentrated in even degrees. Multiplication by $2$ is injective because $R(\Gamma)$ is free abelian on the isomorphism classes of irreducible complex representations of $\Gamma$. By \cite[Corollary~3.2]{Angeltveit}, $(\KU_\Gamma)^\Gamma/2$ is a unital $A_\infty$-algebra over $(\KU_\Gamma)^\Gamma$.

We will now extend scalars from $(\KU_\Gamma)^\Gamma$ to $\KU_\Gamma$. In the category of $\KU_\Gamma$-modules, the unit is $\KU_\Gamma$, and its endomorphism spectrum is $(\KU_\Gamma)^\Gamma$. By \cite{MNN}, the functor $-\otimes_{(\KU_\Gamma)^\Gamma}\KU_\Gamma$ is symmetric monoidal and preserves cofibers. It sends $(\KU_\Gamma)^\Gamma$ to $\KU_\Gamma$, and $(\KU_\Gamma)^\Gamma/2$ to
\[
  \begin{aligned}
    \bigl((\KU_\Gamma)^\Gamma/2\bigr)\otimes_{(\KU_\Gamma)^\Gamma}\KU_\Gamma&\simeq \cofib\bigl(\KU_\Gamma\xrightarrow{2}\KU_\Gamma\bigr)\\
    &=\KU_\Gamma/2.
  \end{aligned}
\]
The functor therefore carries the unital $A_\infty$-algebra structure of $(\KU_\Gamma)^\Gamma/2$ over $(\KU_\Gamma)^\Gamma$ to a unital $A_\infty$-algebra structure of $\KU_\Gamma/2$ over $\KU_\Gamma$.
\end{proof}

We choose an $A_\infty$-structure on $\KU_{\Pin}/2$ and restrict it to $S^1$ so that the multiplication commutes with the action of $j\in\Pin$. For an $S^1$-spectrum $X$ of $\SWF$ type, we consider the groups
\[
  (\KU_{S^1}/2)^k(X)=[X,\Sigma^k(\KU_{S^1}/2)]^{S^1}.
\]
The $A_\infty$-structure makes these groups modules over the ring $\pi_0^{S^1}(\KU_{S^1}/2)=\Ftwo[z^{\pm1}]$. In the proposition below, recall that $t=1-z\in\Ftwo[z^{\pm1}]$.

\begin{prop}\label[prop]{prop:localized-coefficients}
There is a natural isomorphism
\[
  \pi_0^{S^1}\bigl(\widetilde ES^1\wedge(\KU_{S^1}/2)\bigr)\cong\Ftwo[z^{\pm1},t^{-1}].
\]
Under this isomorphism, the map induced by $S^0\to\widetilde ES^1$ is the inclusion of $\Ftwo[z^{\pm1}]$ into its localization $\Ftwo[z^{\pm1},t^{-1}]$.
\end{prop}

\begin{proof}
Let $a_\HH\colon S^0\to S^\HH$ be the Euler class of $\HH$. The unit sphere $S(\infty\HH)$ is a model for $E\Pin$ and for $ES^1$ after restricting to $S^1$. We have
\[
  \widetilde ES^1\simeq S^{\infty\HH}\simeq\operatorname*{hocolim}\bigl(S^0\xrightarrow{a_\HH}S^\HH\xrightarrow{a_\HH}S^{2\HH}\longrightarrow\cdots\bigr).
\]
Smashing with $\widetilde ES^1$ inverts $a_\HH$. After smashing the telescope with $\KU_{S^1}/2$, the Thom isomorphism identifies each map on $\pi_0^{S^1}$ with multiplication by the reduction modulo $2$ of the $\KU_{S^1}$-Euler class of $\HH$ \cite[Proposition~19.12]{GM}. By \cite[Facts~2.7--2.8 and~(7)]{Man14}, the $\KU_{S^1}$-Euler class of $\HH$ is $2-z-z^{-1}$, whose reduction modulo $2$ is
\begin{equation}\label{eul:relations}
  (1-z^{-1})(1-z)=z^{-1}t^2\in\Ftwo[z^{\pm1}].
\end{equation}
It follows that the map induced by $S^0\to\widetilde ES^1$ on coefficients is the inclusion obtained by inverting $z^{-1}t^2$. Since $z$ is a unit, it suffices to invert $t$.
\end{proof}

\begin{df}\label[df]{df:map-lx} \rm
Let $X$ be an $S^1$-spectrum of $\SWF$ type. Choose an equivalence $\alpha_X$ as in \eqref{eq:trivialization}. For a class $x\in (\KU_{S^1}/2)^0(X)$, let $L_X(x)$ be the class represented by the composite
\begin{equation}\label{eq:coord}
  S^0\longrightarrow\widetilde ES^1 \xrightarrow{\alpha_X}\widetilde ES^1\wedge X \xrightarrow{1\wedge x}\widetilde ES^1\wedge(\KU_{S^1}/2).
\end{equation}
By \Cref{prop:localized-coefficients}, this defines a map
\begin{equation}\label{eq:restriction}
  L_X\colon(\KU_{S^1}/2)^0(X)\longrightarrow \bigl(\widetilde ES^1\wedge(\KU_{S^1}/2)\bigr)^0(S^0)\cong\Ftwo[z^{\pm1},t^{-1}].
\end{equation}
\end{df}

We will define the $d$-invariant $d_X$ by using the map $L_X$. Since the construction of $L_X$ involves a choice of the equivalence $\alpha_X$ in \eqref{eq:trivialization}, we will first show that $L_X$ is independent of this choice.

\begin{lem}\label[lem]{lem:localized-unit}
There is a ring isomorphism
\[
  [\widetilde ES^1,\widetilde ES^1]^{S^1}\cong\Z.
\]
\end{lem}

\begin{proof}
We will use the cofiber sequence
\[
  ES^1_+\to S^0\xrightarrow{u}\widetilde E S^1
\]
to obtain the following isomorphisms of abelian groups.
\begin{equation}\label{eq:restrict-unit}
  [\widetilde E S^1,\widetilde E S^1]^{S^1}\xrightarrow{u^*}[S^0,\widetilde E S^1]^{S^1}\xleftarrow{u_*}[S^0,S^0]^{S^1}\cong A(S^1) \cong \Z.
\end{equation}
To show that $u^*$ is an isomorphism, apply $[-,\widetilde E S^1]^{S^1}$ to the cofiber sequence above. Since $\widetilde E S^1$ is nonequivariantly contractible and $ES^1_+$ only has free cells, $[\Sigma^k ES^1_+,\widetilde E S^1]^{S^1}=0$ for every $k\in\Z$, and therefore $u^*$ is an isomorphism.

To show that $u_*$ is an isomorphism, consider the exact sequence
\[
  [S^0,ES^1_+]^{S^1}\longrightarrow [S^0,S^0]^{S^1}\xrightarrow{u_*}[S^0,\widetilde E S^1]^{S^1}\longrightarrow [S^{-1},ES^1_+]^{S^1}.
\]
For a free $n$-cell of $ES^1_+$, the Wirthm\"uller isomorphism gives
\[
  [S^k,S^1_+\wedge S^n]^{S^1}\cong [S^k,S^{n+1}]=\pi_{k-n-1}S^0.
\]
For $k=0,-1$ and $n\geq0$, the group on the right vanishes since $k-n-1<0$. The same vanishing holds for each skeleton of $ES^1_+$. Compactness of $S^k$ allows us to pass to the colimit, $ES^1_+$, so both outside terms in the exact sequence vanish.  Therefore $u_*$ is an isomorphism.

Since $u_*(\id_{S^0})=u=u^*(\id_{\widetilde E S^1})$, the isomorphism $(u^*)^{-1}u_*$ sends $n$ to $n\id_{\widetilde E S^1}$ and therefore preserves multiplication.
\end{proof}

\begin{prop}\label[prop]{prop:lx-independence}
Let $X$ be an $S^1$-spectrum of $\SWF$ type. The map $L_X$ in \Cref{df:map-lx} is independent of the choice of $\alpha_X$.
\end{prop}

\begin{proof}
Let $\alpha'_X\colon\widetilde ES^1\xrightarrow{\simeq}\widetilde ES^1\wedge X$ be another $S^1$-equivalence as in \eqref{eq:trivialization}. Consider the composite
\[
  \widetilde ES^1\xrightarrow{\alpha'_X}\widetilde ES^1\wedge X\xrightarrow{\alpha_X^{-1}}\widetilde ES^1.
\]
By \Cref{lem:localized-unit}, the composition $\alpha_X^{-1}\alpha'_X$ is a unit in $\Z$ and therefore equals $\pm\id$. Composing with $\alpha_X$ gives $\alpha'_X=\pm\alpha_X$. Since the target of \eqref{eq:restriction} has characteristic two, the two choices in \eqref{eq:coord} give the same map $L_X$.
\end{proof}

\begin{prop}\label[prop]{prop:coordinate}
Let $X$ be an $S^1$-spectrum of $\SWF$ type, and let
\[
  L_X\colon(\KU_{S^1}/2)^0(X)\longrightarrow \bigl(\widetilde ES^1\wedge(\KU_{S^1}/2)\bigr)^0(S^0)\cong\Ftwo[z^{\pm1},t^{-1}]
\]
be the map in \Cref{df:map-lx}. There is an integer $d$ such that
\[
  \im(L_X)=t^d\Ftwo[z^{\pm1}]\subseteq\Ftwo[z^{\pm1},t^{-1}].
\]
\end{prop}

\begin{proof}
By \Cref{df:map-lx}, $L_X$ is $\Ftwo[z^{\pm1}]$-linear. It suffices to prove the following two assertions.
\begin{enumerate}
\item There is an integer $n\geq0$ such that $t^n\im(L_X)\subseteq\Ftwo[z^{\pm1}]$.
\item There is an integer $m\geq0$ such that $t^m\in\im(L_X)$.
\end{enumerate}
The first assertion shows that $t^n\im(L_X)$ is an ideal in $\Ftwo[z^{\pm1}]$. The second assertion shows that this ideal contains $t^{m+n}$. Since $\Ftwo[z^{\pm1}]$ is a principal ideal domain, a generator of the ideal must divide $t^{m+n}$, and we can take this generator to be $t^b$.  Taking $d = b-n$ proves the claim.

To prove these assertions, we will use two properties of the $(\KU_{S^1}/2)$-cohomology of a free $S^1$-cell. First, it is finitely generated over $\Ftwo[z^{\pm1}]$ in each degree. Second, it vanishes after inverting $t$. For a free $S^1$-cell in degree $q$, the induction-restriction adjunction gives
\[
  \begin{aligned}
    (\KU_{S^1}/2)^r(S^1_+\wedge S^q)&=[S^1_+\wedge S^q,\Sigma^r(\KU_{S^1}/2)]^{S^1}\\
    &\cong [S^q,\Sigma^r(\KU/2)].
  \end{aligned}
\]
This isomorphism restricts a map to the copy of $S^q$ over $1\in S^1$. On coefficients, it forgets the $S^1$-action, and $z$ acts by $1$, so $t$ acts by zero. Therefore, we obtain an isomorphism of $\Ftwo[z^{\pm1}]$-modules
\[
  (\KU_{S^1}/2)^r(S^1_+\wedge S^q)\cong
  \begin{cases}
    \Ftwo[z^{\pm1}]/(t)\cong\Ftwo & \text{if } r-q \text{ is even},\\
    0 & \text{if } r-q \text{ is odd}.
  \end{cases}
\]
In either case the module is finitely generated over $\Ftwo[z^{\pm1}]$ and is killed by $t$. Geometrically, smashing with $\widetilde ES^1$ kills every free $S^1$-cell and, by \Cref{prop:localized-coefficients}, inverts $t$ on the coefficients of $\KU_{S^1}/2$.

To prove the first assertion, note that the cohomology of the fixed cell $S^0$ is $\Ftwo[z^{\pm1}]$ in even degrees and zero in odd degrees. In each degree, every cell therefore has finitely generated cohomology over $\Ftwo[z^{\pm1}]$. The long exact sequences of the finite cell filtration show by induction that $(\KU_{S^1}/2)^r(X)$ is a finitely generated $\Ftwo[z^{\pm1}]$-module for every $r$.

In particular, this shows that $\im(L_X)$ is a finitely generated $\Ftwo[z^{\pm1}]$-module. We can choose $n\geq0$ so that $t^n$ clears the denominators of a finite set of generators. This proves the first assertion.

To prove the second assertion, we will show that $L_X$ becomes an isomorphism after inverting $t$. Consider the quotient map $p\colon X_k\to X_k/X_{k-1}\simeq S^0$ and the inclusion $i\colon X_k\to X$. Both $X_{k-1}$ and $X/X_k$ are built from free cells, so their cohomology vanishes after inverting $t$. Therefore $p^*$ and $i^*$ become isomorphisms in every degree. In particular, the localized cohomology of $X$ vanishes in odd degrees. By construction, $\alpha_X$ is the composite
\[
  \alpha_X\colon\widetilde ES^1\xrightarrow{(1\wedge p)^{-1}}\widetilde ES^1\wedge X_k\xrightarrow{1\wedge i}\widetilde ES^1\wedge X.
\]
After inverting $t$, the map $L_X$ becomes an isomorphism because it is the composite $(p^*)^{-1}i^*$ of the following isomorphisms:
\begin{equation}\label{eq:fixed-stage}
  \begin{aligned}
    (\KU_{S^1}/2)^0(X)[t^{-1}]&\xrightarrow{i^*}(\KU_{S^1}/2)^0(X_k)[t^{-1}]\\
    &\xrightarrow{(p^*)^{-1}}(\KU_{S^1}/2)^0(S^0)[t^{-1}]\\
    &\cong\Ftwo[z^{\pm1},t^{-1}].
  \end{aligned}
\end{equation}
Choose a preimage $x/t^m$ of $1$, where $x\in(\KU_{S^1}/2)^0(X)$ and $m\geq0$. Then $L_X(x)/t^m=1$, so $L_X(x)=t^m$.  This proves the second assertion.
\end{proof}

\begin{df}\label[df]{df:exponent} \rm
Let $X$ be an $S^1$-spectrum of $\SWF$ type. The \textbf{$d$-invariant} of $X$ is the unique integer $d_X$ such that
\[
  \im(L_X)=t^{d_X}\Ftwo[z^{\pm1}] \subseteq\Ftwo[z^{\pm1},t^{-1}],
\]
as in \Cref{prop:coordinate}.
\end{df}

\begin{rmk}\label[rmk]{rmk:fixed-cell-restriction} \rm
The map
\[
  L_X\colon(\KU_{S^1}/2)^0(X)\longrightarrow \bigl(\widetilde ES^1\wedge(\KU_{S^1}/2)\bigr)^0(S^0)\cong\Ftwo[z^{\pm1},t^{-1}]
\]
of \Cref{df:map-lx} plays the role of restriction from $X$ to the fixed cell $S^0$. More precisely, suppose that $X$ has no cells in negative degrees and that its $S^1$-CW decomposition begins with the fixed cell $S^0$. Then we have an inclusion map $i_X\colon S^0\to X$. Since the cofiber of $i_X$ is built from free cells, we may take $\alpha_X=1\wedge i_X$. For this choice, $L_X$ is the restriction $i_X^*$ followed by the inclusion of the coefficient ring into the ring obtained by inverting $t$.
\[
  \begin{tikzcd}[column sep=2em,row sep=1.5em]
    L_X\colon(\KU_{S^1}/2)^0(X)\arrow[r,"i_X^*"] & (\KU_{S^1}/2)^0(S^0)\arrow[r,hook]\arrow[d,equal] & \bigl(\widetilde ES^1\wedge(\KU_{S^1}/2)\bigr)^0(S^0)\arrow[d,equal]\\
    & \Ftwo[z^{\pm1}]\arrow[r,hook] & \Ftwo[z^{\pm1},t^{-1}]
  \end{tikzcd}
\]
In particular, $t^{d_X}\in\im(L_X)\subseteq\Ftwo[z^{\pm1}]$, so $d_X\geq0$.

In general, the fixed cell $X_k/X_{k-1}\simeq S^0$ may occur only as a subquotient of $X$. Smashing with $\widetilde ES^1$ allows us to invert the quotient map $X_k\to S^0$ and define $L_X$ even when there is no local map $S^0\to X$.
\end{rmk}

\subsection{\texorpdfstring{Basic properties of $d_X$}{Basic properties of d\_X}}

In this subsection, we will show that $d_X$ is monotone under local maps and compute it for the representation spheres $S^{m\HH}$ and $S^{\mathbb C}$.

\begin{prop}\label[prop]{prop:monotone}
If $f\colon X\to Y$ is a local map between $S^1$-spectra of $\SWF$ type, then $d_X\leq d_Y$. More precisely, for every $y\in(\KU_{S^1}/2)^0(Y)$, we have
\[
  L_X(f^*y)=L_Y(y).
\]
\end{prop}

\begin{proof}
Let $\alpha_X$ and $\alpha_Y$ be the equivalences used to define $L_X$ and $L_Y$ in \Cref{df:map-lx}. Consider the composite map
\[
  \widetilde ES^1\xrightarrow{\alpha_X}\widetilde ES^1\wedge X\xrightarrow{1\wedge f}\widetilde ES^1\wedge Y\xrightarrow{\alpha_Y^{-1}}\widetilde ES^1.
\]
By \Cref{lem:localized-unit}, this composite $\alpha_Y^{-1}(1\wedge f)\alpha_X$ is
\[
  n \in \mathbb{Z} \cong [\widetilde ES^1, \widetilde ES^1]^{S^1}
\]
for some $n$. Since $f$ is local, applying $\Phi^{S^1}$ to the composite gives a self-equivalence of $S^0$. Therefore $n=\pm1$ and so $(1\wedge f)\alpha_X=\pm\alpha_Y$ as $S^1$-maps.  This implies that
\[
  L_X(f^*y)=\pm L_Y(y)=L_Y(y),
\]
because the target has characteristic two. In particular, $\im(L_Y) \subseteq \im(L_X)$. By \Cref{df:exponent}, we have
\[
  t^{d_Y}\Ftwo[z^{\pm1}]=\im(L_Y)\subseteq\im(L_X)=t^{d_X}\Ftwo[z^{\pm1}].
\]
It follows that $d_X\leq d_Y$.
\end{proof}

\begin{prop}\label[prop]{prop:spheres}
For every $m\in\Z$, we have
\[
  d_{S^{m\HH}}=2m.
\]
More precisely, if $\tau_m\in(\KU_{S^1}/2)^0(S^{m\HH})$ is the reduction modulo two of the $S^1$-equivariant Thom class of $m\HH$, then
\[
  L_{S^{m\HH}}(\tau_m)=z^{-m}t^{2m}.
\]
\end{prop}

\begin{proof}
We obtain $\tau_m$ by restricting the $\Pin$-equivariant Thom class to $S^1$ and reducing modulo two. For $m=0$, we have $\tau_0=1$ and $L_{S^0}(1)=1$. For $m>0$, the inclusion of the fixed cell is
\[
  a_{m\HH}\colon S^0\longrightarrow S^{m\HH}.
\]
By \Cref{rmk:fixed-cell-restriction}, $L_{S^{m\HH}}$ is the composite
\[
  (\KU_{S^1}/2)^0(S^{m\HH})\xrightarrow{a_{m\HH}^*}(\KU_{S^1}/2)^0(S^0)=\Ftwo[z^{\pm1}]\hookrightarrow\Ftwo[z^{\pm1},t^{-1}].
\]
Pulling back the Thom class $\tau_m$ along $a_{m\HH}$ gives the Euler class of $m\HH$. By multiplicativity and \eqref{eul:relations},
\[
  L_{S^{m\HH}}(\tau_m)=a_{m\HH}^*\tau_m=(a_{\HH}^*\tau_1)^m=z^{-m}t^{2m}.
\]
This shows $d_{S^{m\HH}}=2m$ for $m \geq 0$.

We will now compute $L_{S^{-m\HH}}(\tau_{-m})$ for $m>0$. Desuspending $a_{m\HH}$ by $m\HH$ gives
\[
  S^{-m\HH}\xrightarrow{1\wedge a_{m\HH}}S^{-m\HH}\wedge S^{m\HH}\simeq S^0.
\]
Since $\HH^{S^1}=0$, this map induces the identity on geometric $S^1$-fixed points and is therefore local. We take $\tau_{-m}$ to be the inverse Thom class, so its external product with $\tau_m$ is $1$. 

Pulling back this product along \(1\wedge a_{m\mathbb H}\) leaves \(\tau_{-m}\) unchanged and replaces \(\tau_m\) by the Euler class \(a_{m\mathbb H}^*\tau_m\). Thus
\[
(1\wedge a_{m\mathbb H})^*(1)
=(a_{m\mathbb H}^*\tau_m)\tau_{-m}
=z^{-m}t^{2m}\tau_{-m}.
\]
\Cref{prop:monotone} shows that
\[
  1=L_{S^0}(1)=z^{-m}t^{2m}L_{S^{-m\HH}}(\tau_{-m}).
\]
Therefore,
\[
  L_{S^{-m\HH}}(\tau_{-m})=z^mt^{-2m}.
\]
It follows that $d_{S^{m\HH}}=2m$ for all $m \in \mathbb{Z}$.
\end{proof}

\begin{samepage}
\begin{exam}\label[exam]{ex:circle-line} \rm
Let $\mathbb C$ be the complex line on which $S^1$ acts by scalar multiplication. The cofiber sequence
\[
  S^1_+\xrightarrow{c} S^0\xrightarrow{a_{\mathbb C}} S^{\mathbb C}
\]
makes $S^{\mathbb C}$ into an $S^1$-spectrum of $\SWF$ type. As in the proof of \Cref{prop:coordinate}, the collapse map $c$ induces restriction to the trivial subgroup. In degree zero we obtain the exact sequence
\[
  (\KU_{S^1}/2)^0(S^{\mathbb C})\xrightarrow{a_{\mathbb C}^*}\Ftwo[z^{\pm1}]\xrightarrow{p(z)\mapsto p(1)}\Ftwo.
\]
By \Cref{rmk:fixed-cell-restriction}, we have $\im(L_{S^{\mathbb C}})=\im(a_{\mathbb C}^*)=t\Ftwo[z^{\pm1}]$. It follows that $d_{S^{\mathbb C}}=1$.
\end{exam}
\end{samepage}

\begin{exam}\label[exam]{ex:orbit} \rm
Let $P$ be the $\Pin$-spectrum defined by the cofiber sequence
\[
  \Pin_+\xrightarrow{c} S^0\xrightarrow{i_P} P,
\]
where $c$ is the collapse map. We will show that $d_P=1$ and that $L_P$ is injective. 

The restriction of $P$ from $\Pin$ to $S^1$ is the cofiber of the map 
$(S^1\sqcup S^1)_{+}\to S^0$ so is homotopy equivalent to $S^{\mathbb{C}}\vee \Sigma^1 S^1_{+}$. This $S^1$-spectrum is locally equivalent to $S^{\mathbb{C}}$. So we have $d_{P}=1$. Note that 
\[\begin{split}
(KU_{S^1}/2)^0(S^{\mathbb{C}}\vee \Sigma^1 S^1_{+})&\cong (KU_{S^1}/2)^0(S^{\mathbb{C}})\oplus (KU_{S^1}/2)^1(S^1_{+})\\
&\cong (KU_{S^1}/2)^0(S^{\mathbb{C}})\\
&\cong  \mathbb{F}_2[z^{\pm 1}]\cdot t    
\end{split}\]
So the map $L_{P}$ is injective.
\end{exam}

\section{Duality and additivity of the \texorpdfstring{$d$}{d}-invariant}\label{sec:duality-and-additivity}

Let $X$ and $Y$ be $S^1$-spectra of $\SWF$ type. In this section, we will compute the $d$-invariants of the Spanier--Whitehead dual $DX$ and the smash product $X\wedge Y$ in terms of $d_X$ and $d_Y$.

\begin{thm}[Duality]\label[thm]{thm:duality}
Let $X$ be an $S^1$-spectrum of $\SWF$ type. Then
\[
  d_{DX}=-d_X.
\]
\end{thm}

\begin{thm}[Additivity]\label[thm]{thm:additivity}
Let $X$ and $Y$ be $S^1$-spectra of $\SWF$ type. Then
\[
  d_{X\wedge Y}=d_X+d_Y.
\]
\end{thm}

To prove these results, we will first use the external product to establish the subadditivity inequality
\[
  d_{X\wedge Y}\leq d_X+d_Y.
\]
The main step is to prove \Cref{thm:duality} by computing the image of the map $L_{DX}$. Applying subadditivity to $DX$ and $DY$ then gives the reverse inequality, proving \Cref{thm:additivity}.

Unless otherwise indicated, all tensor products and $\Hom$ groups in this section are taken over $\Ftwo[z^{\pm1}]$.

\subsection{External products and subadditivity}

Restricting the $\Pin$-equivariant multiplication in \Cref{prop:ku-product} to $S^1$ gives a map of $\KU_{S^1}$-modules
\[
  \mu\colon(\KU_{S^1}/2)\otimes_{\KU_{S^1}}(\KU_{S^1}/2)\longrightarrow\KU_{S^1}/2.
\]
It induces the external products
\[
  (\KU_{S^1}/2)^k(X)\otimes(\KU_{S^1}/2)^{k'}(Y) \xrightarrow{\boxtimes}(\KU_{S^1}/2)^{k+k'}(X\wedge Y).
\]
This external product is $\Ftwo[z^{\pm1}]$-bilinear because the multiplication $\mu$ is $\KU_{S^1}$-linear and every element of $\Ftwo[z^{\pm1}]$ lifts to an element of $\pi_0^{S^1}\KU_{S^1}=\Z_{(2)}[z^{\pm1}]$. Moreover, when $X=Y=S^0$, the external product in degree zero agrees with the usual multiplication
\[
  \Ftwo[z^{\pm1}]\otimes\Ftwo[z^{\pm1}]\longrightarrow\Ftwo[z^{\pm1}],
\]
where $p(z)\otimes q(z)\mapsto p(z)q(z)$.

\begin{prop}\label[prop]{prop:external-product}
Let $X$ and $Y$ be $S^1$-spectra of $\SWF$ type. For every $x\in(\KU_{S^1}/2)^0(X)$ and $y\in(\KU_{S^1}/2)^0(Y)$, we have the equality
\begin{equation}\label{eul:coordinate}
  L_{X\wedge Y}(x\boxtimes y)=L_X(x)L_Y(y).
\end{equation}
\end{prop}

\begin{proof}
Smashing $S^0\to\widetilde ES^1$ with $\widetilde ES^1$ gives an equivalence
\[
  \widetilde ES^1 \simeq \widetilde ES^1 \wedge \widetilde ES^1.
\]
We can take $\alpha_{X\wedge Y}$ in \eqref{eq:trivialization} to be the composite
\[
  \widetilde ES^1\xrightarrow{\simeq}(\widetilde ES^1)^{\wedge 2}\xrightarrow{\alpha_X\wedge\alpha_Y}(\widetilde ES^1\wedge X)\wedge(\widetilde ES^1\wedge Y)\xrightarrow{\simeq}\widetilde ES^1\wedge X\wedge Y.
\]
With this choice, smashing the two maps in \eqref{eq:coord} representing $L_X(x)$ and $L_Y(y)$ and applying $\mu$ gives the map representing $L_{X\wedge Y}(x\boxtimes y)$. The product on the localization is $\Ftwo[z^{\pm1}]$-bilinear and agrees with ordinary multiplication on $\Ftwo[z^{\pm1}]$. Clearing denominators shows that it agrees with ordinary multiplication on $\Ftwo[z^{\pm1},t^{-1}]$ as well.
\end{proof}

\begin{prop}\label[prop]{prop:subadditivity}
Let $X$ and $Y$ be $S^1$-spectra of $\SWF$ type. Then
\begin{equation}\label{eq:subadditive}
  d_{X\wedge Y}\leq d_X+d_Y.
\end{equation}
\end{prop}

\begin{proof}
By \Cref{df:exponent}, we can choose $x$ and $y$ with $L_X(x)=t^{d_X}$ and $L_Y(y)=t^{d_Y}$. \Cref{prop:external-product} shows that
\[
  \begin{aligned}
    t^{d_X+d_Y}&=L_X(x) L_Y(y)\\
    &= L_{X\wedge Y}(x\boxtimes y)\in t^{d_{X\wedge Y}}\Ftwo[z^{\pm1}].
  \end{aligned}
\]
This shows that $d_X + d_Y \geq d_{X \wedge Y}$, as desired.
\end{proof}

\subsection{Duality}\label{subsec:duality}

\Cref{thm:duality} is a direct consequence of the following result, which describes $\im(L_{DX})$ in terms of $\im(L_X)$.

\begin{prop}\label[prop]{prop:lifting-criterion}
Let $X$ be an $S^1$-spectrum of $\SWF$ type. An element
\[
  c\in\Ftwo[z^{\pm1},t^{-1}]
\]
is in $\im(L_{DX})$ if and only if $c\,L_X(x)\in\Ftwo[z^{\pm1}]$ for every $x\in(\KU_{S^1}/2)^0(X)$.
\end{prop}

\begin{proof}[Proof of \Cref{thm:duality}]
Since $t^{d_X}$ generates $\im(L_X)$, \Cref{prop:lifting-criterion} gives
\[
  \begin{aligned}
    \im(L_{DX}) &=\{c\in\Ftwo[z^{\pm1},t^{-1}] \mid ct^{d_X}\in\Ftwo[z^{\pm1}]\}\\
    &=t^{-d_X}\Ftwo[z^{\pm1}].
  \end{aligned}
\]
Therefore $d_{DX}=-d_X$.
\end{proof}
\smallskip

We now prove \Cref{prop:lifting-criterion}. For the forward implication, we pull back the external product \(x\boxtimes y\) along the coevaluation map
\[
\operatorname{coev}_X\colon S^0\longrightarrow X\wedge DX.
\]
\smallskip

\begin{lem}\label[lem]{lem:coevaluation-product}
Let $X$ be an $S^1$-spectrum of $\SWF$ type. For $x\in(\KU_{S^1}/2)^0(X)$ and $y\in(\KU_{S^1}/2)^0(DX)$, we have
\begin{equation}\label{eq:integral-test}
  L_X(x)L_{DX}(y)=\coev_X^*(x\boxtimes y)\in\Ftwo[z^{\pm1}].
\end{equation}
\end{lem}

\begin{proof}
Since geometric $S^1$-fixed points preserve duality and $\Phi^{S^1}X\simeq S^0$, the map $\Phi^{S^1}\coev_X$ is the coevaluation map for $S^0$. It follows that $\coev_X$ is local. Since $L_{S^0}$ is the inclusion into the localization, \Cref{prop:external-product} and \Cref{prop:monotone} give
\[
  \begin{aligned}[b]
    L_X(x)L_{DX}(y)&=L_{X\wedge DX}(x\boxtimes y)\\
    &=L_{S^0}\bigl(\coev_X^*(x\boxtimes y)\bigr)\\
    &=\coev_X^*(x\boxtimes y).
  \end{aligned}\qedhere
\]
\end{proof}

This proves the forward implication of \Cref{prop:lifting-criterion}. Conversely, suppose that
\[
cL_X(x)\in\mathbb F_2[z^{\pm1}]
\]
for every \(x\in(KU_{S^1}/2)^0(X)\). We must show that \(c\) lifts to a class in \((KU_{S^1}/2)^0(DX)\).
\medskip

Our proof is motivated by Manolescu's proof of the duality formulas for the invariants $a,b,c$ \cite[Proposition~2.13]{Man16} and their $S^1$-equivariant analogue \cite[\S2.6]{Man16}. The main ingredient in his proof is the long exact sequence relating Borel, co-Borel, and Tate homology. We will construct an analogous exact sequence in $S^1$-equivariant $K$-theory.

To determine when $c\,L_X(x)\in\Ftwo[z^{\pm1}]$ for every $x$, let
\[
  J=\Ftwo[z^{\pm1},t^{-1}]/\Ftwo[z^{\pm1}].
\]
For $a\in\Ftwo[z^{\pm1},t^{-1}]$, let $[a]$ denote its image in $J$. For each $c\in\Ftwo[z^{\pm1},t^{-1}]$, define the map $\lambda(c)$ to be
\[
  \begin{aligned}
    \lambda(c)\colon(\KU_{S^1}/2)^0(X)&\longrightarrow J,\\
    x&\longmapsto[c\,L_X(x)].
  \end{aligned}
\]
Since $[a]=0$ precisely when $a\in\Ftwo[z^{\pm1}]$, the condition in \Cref{prop:lifting-criterion} is equivalent to $\lambda(c)=0$. Therefore, it suffices to show that the sequence
\begin{equation}\label{eq:lifting-sequence}
  (\KU_{S^1}/2)^0(DX)\xrightarrow{L_{DX}}\Ftwo[z^{\pm1},t^{-1}]\xrightarrow{\lambda}\Hom\bigl((\KU_{S^1}/2)^0(X),J\bigr)
\end{equation}
is exact in the middle.

\begin{lem}\label[lem]{lem:injectivity-of-J}
The $\Ftwo[z^{\pm1}]$-module $J$ is injective, and so $\Hom(-,J)$ is exact.
\end{lem}

\begin{proof}
Since $t$ acts surjectively on $J$ and elements coprime to $t$ act invertibly, $J$ is divisible and is therefore injective over the PID $\Ftwo[z^{\pm1}]$.
\end{proof}

To show that the sequence \eqref{eq:lifting-sequence} is exact in the middle, we smash the cofiber sequence
\[
  ES^1_+\longrightarrow S^0\longrightarrow \widetilde ES^1
\]
with $\KU_{S^1}/2$ and rotate once. We obtain the cofiber sequence
\begin{equation}\label{dual:triangle}
  \KU_{S^1}/2\longrightarrow\widetilde ES^1\wedge(\KU_{S^1}/2) \xrightarrow{q}\Sigma ES^1_+\wedge(\KU_{S^1}/2) \xrightarrow{\partial}\Sigma(\KU_{S^1}/2).
\end{equation}
Our choices of $ES^1$ and $\KU_{S^1}/2$ make \eqref{dual:triangle} the restriction of the corresponding $\Pin$-equivariant cofiber sequence. We will use this in the proof of \Cref{lem:torsion-duality}.

By \Cref{prop:localized-coefficients} and Bott periodicity, the first map induces the inclusion into the localization in even degrees, and both groups vanish in odd degrees. It follows that $\pi_k^{S^1}\bigl(\Sigma ES^1_+\wedge(\KU_{S^1}/2)\bigr)$ is $J$ for $k$ even and zero for $k$ odd. In degree zero, $q_*$ sends $a$ to $[a]$.

Applying $[DX,-]^{S^1}$ to the sequence \eqref{dual:triangle} gives the following exact sequence.
\[
  (\KU_{S^1}/2)^0(DX)\xrightarrow{L_{DX}}\underbrace{[DX,\widetilde ES^1\wedge(\KU_{S^1}/2)]^{S^1}}_{\cong\,\Ftwo[z^{\pm1},t^{-1}]}\xrightarrow{q_*}[DX,\Sigma ES^1_+\wedge(\KU_{S^1}/2)]^{S^1}.
\]
Under the identification of the middle term given by \eqref{eq:fixed-stage} for $DX$, the first map is $L_{DX}$. In \Cref{dual:comparison}, we identify the third term with
\[
  \Hom\bigl((\KU_{S^1}/2)^0(X),J\bigr).
\]
In \Cref{lem:duality-sequence}, we show that under these identifications $q_*=\lambda$. We state both lemmas in all degrees since we need the case $k=0$ here and the case $k=1$ in the proof of \Cref{lem:torsion-duality}.

\begin{lem}\label[lem]{dual:comparison}
For a finite $S^1$-spectrum $X$ and every $k\in\Z$, there is a natural isomorphism
\[
 \Psi_X^k\colon[DX,\Sigma^{1-k}ES^1_+\wedge(\KU_{S^1}/2)]^{S^1} \xrightarrow{\ \cong\ }\Hom\bigl((\KU_{S^1}/2)^k(X),J\bigr) .
\]
\end{lem}

\begin{proof}
Our strategy is to first construct \(\Psi_X^k\) as a natural homomorphism.
\smallskip

Note that both sides are homology theories on finite \(S^1\)-spectra: Spanier–Whitehead duality identifies the source with
\[
\pi_k^{S^1}\bigl(X\wedge\Sigma ES^1_+
\wedge(KU_{S^1}/2)\bigr),
\]
and the target is obtained by applying the exact functor \(\operatorname{Hom}(-,J)\) to cohomology.
\smallskip

Thus, by cellular induction and the five lemma, it suffices to prove that \(\Psi_X^k\) is an isomorphism for \(X=(S^1/H)_+\) for every closed subgroup \(H\subset S^1\) in every degree \(k\).
\bigskip

We first construct \(\Psi_X^k\) with \(k=0\). Given
\[
y\in[DX,\Sigma ES^1_+\wedge(KU_{S^1}/2)]^{S^1},
\]
we want to associate to \(y\) an \(\mathbb F_2[z^{\pm1}]\)-linear homomorphism
\[
(KU_{S^1}/2)^0(X)\longrightarrow J.
\]
Recall that
\[
J=\pi_0^{S^1}\bigl(\Sigma ES^1_+\wedge(KU_{S^1}/2)\bigr).
\]
For \(x\in(KU_{S^1}/2)^0(X)\), define \(\Psi_X^0(y)(x)\) to be the class represented by the composite
\[
\begin{aligned}
S^0
\xrightarrow{\operatorname{coev}_X}X\wedge DX
\xrightarrow{x\wedge y}
(KU_{S^1}/2)\wedge\Sigma ES^1_+\wedge(KU_{S^1}/2)
\longrightarrow
\Sigma ES^1_+\wedge(KU_{S^1}/2),
\end{aligned}
\]
where the last map is induced by the multiplication \(\mu\).
\bigskip

Note that \(\mu\) is \(KU_{S^1}\)-linear and every element of \(\mathbb F_2[z^{\pm1}]\) lifts to an element of \(\pi_0^{S^1}KU_{S^1}=\mathbb Z_{(2)}[z^{\pm1}]\). Consequently, \(\Psi_X^0(y)\) is \(\mathbb F_2[z^{\pm1}]\)-linear for any fixed \(y\), and \(\Psi_X^0\) itself is also \(\mathbb F_2[z^{\pm1}]\)-linear in \(y\).
\smallskip

We next verify the naturality of \(\Psi_X^0\). Let \(f:X\to Y\) be an \(S^1\)-equivariant stable map. Recall that
\[
(f\wedge 1)\circ\operatorname{coev}_X
=(1\wedge Df)\circ\operatorname{coev}_Y
\colon S^0\longrightarrow Y\wedge DX.
\]
Thus, for every \(x\in(KU_{S^1}/2)^0(Y)\) and \(y\in[DX,\Sigma ES^1_+\wedge(KU_{S^1}/2)]^{S^1}\), we have
\[
\begin{aligned}
\Psi_Y^0((Df)^*y)(x)
=\operatorname{coev}_Y^*(x\boxtimes(Df)^*y)
=\operatorname{coev}_X^*(f^*x\boxtimes y)
=\Psi_X^0(y)(f^*x).
\end{aligned}
\]
This proves the naturality of \(\Psi_X^0\).
\bigskip

For general \(k\), we only need to define \(\Psi_X^k\) by applying the same construction to \(\Sigma^{-k}X\). The naturality follows as well.
\bigskip

Now it suffices to show that \(\Psi_X^k\) is an isomorphism for all \(X=(S^1/H)_+\). Note that \((S^1/S^1)_+=S^0\), while any \((S^1/C_n)_+\) fits into the cofiber sequence
\[
  (S^1/C_n)_+\longrightarrow S^0\longrightarrow S^V
\]
where \(V\) is the complex line on which \(w\in S^1\) acts by multiplication by \(w^n\). Thus, it suffices to prove that \(\Psi^k_{S^V}\) is an isomorphism for any \(k\in\mathbb{Z}\) and any finite dimensional \(S^1\)-complex representation \(V\).
\medskip

Let \(t_V\) denote the reduction modulo two of the Thom class. Since the reduction map \(KU_{S^1}\to KU_{S^1}/2\) is the unit of \(\mu\), multiplication by \(t_V\) agrees with the action of the integral Thom class.
\smallskip

Since \((KU_{S^1}/2)^0(S^V)\) is free over \(\mathbb F_2[z^{\pm1}]\) on \(t_V\), evaluation at \(t_V\) gives an isomorphism
\[
\operatorname{Hom}((KU_{S^1}/2)^0(S^V),J)
\xrightarrow{\cong}J.
\]
Under Spanier–Whitehead duality, composing \(\Psi_{S^V}^0\) with this evaluation map gives precisely the Thom isomorphism
\[
\begin{aligned}
&\pi_0^{S^1}(S^V\wedge\Sigma ES^1_+\wedge(KU_{S^1}/2))\\
&\xrightarrow{\ \cdot t_V\ }
\pi_0^{S^1}(\Sigma ES^1_+\wedge(KU_{S^1}/2))=J.
\end{aligned}
\]
Thus \(\Psi_{S^V}^0\) is an isomorphism. The same conclusion holds in every even degree by compatibility with Bott periodicity:
\[
\Psi_{S^V}^{2m}(\beta^m y)(\beta^{-m}t_V)
=\Psi_{S^V}^0(y)(t_V).
\] 
In odd degrees both sides vanish.
\end{proof}
\bigskip

\begin{lem}\label[lem]{lem:duality-sequence}
Let $X$ be a $S^1$-spectrum of $\SWF$ type, then there is a natural long exact sequence
\begin{small}
\begin{align}
  \cdots &\to (\KU_{S^1}/2)^{-k}(DX)\to (\KU_{S^1}/2)^{-k}(DX)[t^{-1}]\xrightarrow{q_*}\Hom\bigl((\KU_{S^1}/2)^k(X),J\bigr)\notag\\
  &\xrightarrow{\partial}(\KU_{S^1}/2)^{1-k}(DX)\to (\KU_{S^1}/2)^{1-k}(DX)[t^{-1}]\to\cdots .\label{dual:sequence}
\end{align}
\end{small}
for every $k \in \mathbb{Z}$.  When $k=0$, $q_*=\lambda$.
\end{lem}

\begin{proof}
The long exact sequence is obtained by applying $[DX,-]^{S^1}$ to \eqref{dual:triangle}.  In degree $-k$, the first term is $(\KU_{S^1}/2)^{-k}(DX)$. Since $DX$ is finite, mapping out of $DX$ commutes with the telescope in the proof of \Cref{prop:localized-coefficients}. This identifies the second term with the localization of the first.
\[
  [DX,\Sigma^{-k}(\widetilde ES^1\wedge(\KU_{S^1}/2))]^{S^1}\cong(\KU_{S^1}/2)^{-k}(DX)[t^{-1}].
\]
By \Cref{dual:comparison}, 
\[
  [DX,\Sigma^{1-k}ES^1_+\wedge(\KU_{S^1}/2)]^{S^1} \cong \Hom\bigl((\KU_{S^1}/2)^k(X),J\bigr).
\]
This gives the long exact sequence \eqref{dual:sequence}.

Let $X$ be an $S^1$-spectrum of $\SWF$ type. Let $k=0$ in \eqref{dual:sequence} gives the sequence 
\[(\KU_{S^1}/2)^0(DX)\xrightarrow{L_{DX}}\Ftwo[z^{\pm1},t^{-1}]\xrightarrow{q_*}\Hom\bigl((\KU_{S^1}/2)^0(X),J\bigr)
\]
that is exact in the middle. We will now show that $q_*=\lambda$. For $c\in\Ftwo[z^{\pm1},t^{-1}]$, we can write $c$ as 
\[
  c=\frac{L_{DX}(y)}{t^n}
\]
with $y\in(\KU_{S^1}/2)^0(DX)$ and $n\geq0$. Since $q$ is a map of $(\KU_{S^1}/2)$-modules, we can evaluate $q_*(c)$ at $x\in(\KU_{S^1}/2)^0(X)$ by first pairing $x$ with $y/t^n$ in the localization and then passing to the quotient $J$. By the construction in \Cref{dual:comparison} and the formula in \Cref{lem:coevaluation-product}, we have
\begin{align}
  q_*(c)(x)&=\left[\frac{\coev_X^*(x\boxtimes y)}{t^n}\right]\notag\\
  &=\left[\frac{L_X(x)L_{DX}(y)}{t^n}\right]\label{dual:functional}\\
  &=[c\,L_X(x)]\notag\\
  &=\lambda(c)(x).\notag\qedhere
\end{align}
\end{proof}

\begin{proof}[Proof of \Cref{prop:lifting-criterion}]
\Cref{lem:coevaluation-product} proves the forward direction. For the converse, take $k=0$ in \Cref{lem:duality-sequence}. Since $q_*=\lambda$, the sequence \eqref{eq:lifting-sequence} is exact in the middle. Suppose that
\[
  c\,L_X(x)\in\Ftwo[z^{\pm1}]
\]
for every $x\in(\KU_{S^1}/2)^0(X)$. By definition, $\lambda(c)=0$. It follows by exactness that $c\in\im(L_{DX})$.
\end{proof}

\subsection{Additivity}

\begin{proof}[Proof of \Cref{thm:additivity}]
Since $D(X\wedge Y)\simeq DX\wedge DY$, applying \Cref{prop:subadditivity} to $DX$ and $DY$ and using \Cref{thm:duality} gives
\[
  -d_{X\wedge Y}=d_{D(X\wedge Y)}=d_{DX\wedge DY}\leq d_{DX}+d_{DY}=-d_X-d_Y.
\]
Therefore $d_X + d_Y \leq d_{X \wedge Y}$. Combined with \cref{prop:subadditivity}, this shows that $d_{X\wedge Y}=d_X+d_Y$.
\end{proof}

The local equivalence classes of $S^1$-spectra of $\SWF$ type form an abelian group under smash product. Since geometric fixed points commute with smash products, smashing with an $S^1$-spectrum of $\SWF$ type preserves local maps. The evaluation and coevaluation maps give a local equivalence $X\wedge DX\sim_{\mathrm{loc}}S^0$. By \Cref{prop:monotone} and \Cref{thm:additivity}, the assignment $[X]\mapsto d_X$ defines a homomorphism from this group to $\Z$. Since $d_{S^{\mathbb C}}=1$ by \Cref{ex:circle-line}, we have $d_{S^{m\mathbb C}}=m$ for every $m\in\Z$. In particular, this homomorphism is surjective.

\begin{exam}\label[exam]{ex:torus} \rm
Lifting the standard cell decomposition of $S(\HH)/\Pin\cong\mathbb{RP}^2$ to $S(\HH)$ and taking the unreduced suspension gives a $\Pin$-cell filtration
\[
  S^0\subset P\subset Q\subset S^{\HH}.
\]
Here $P$ is as in \Cref{ex:orbit}. Writing $\HH=\mathbb C\oplus j\mathbb C$, we can take $Q$ to be the unreduced suspension of the torus $\{u+jv\in S(\HH)\mid |u|=|v|\}$ lying over $\mathbb{RP}^1$ (see \cite[Example~3.7]{Man14}). We also have $Q\simeq S^{\HH}\wedge DP$ (see \cite[Example~2.14]{Man16}). Applying \Cref{thm:duality} and \Cref{thm:additivity}, we obtain
\[
  d_Q=d_{S^{\HH}}+d_{DP}=2-d_P=1.
\]
\end{exam}

We now return to \Cref{thm:divisibility}. Choose local $\Pin$-maps witnessing the local equivalence $X^{\wedge n}\sim_{\mathrm{loc}}S^{m\HH}$.
\[
  S^{m\HH}\xrightarrow{f}X^{\wedge n}\xrightarrow{g}S^{m\HH}.
\]
Restricting $f$ and $g$ to $S^1$ gives local $S^1$-maps. Applying \Cref{prop:monotone} to these maps and using \Cref{prop:spheres}, we get
\[
  2m=d_{S^{m\HH}}\leq d_{X^{\wedge n}}\leq d_{S^{m\HH}}=2m.
\]
It follows from \Cref{thm:additivity} that
\begin{equation}\label{dual:exponents}
  nd_X=d_{X^{\wedge n}}=d_{S^{m\HH}}=2m.
\end{equation}
If $n$ is odd, then $n\mid m$, and we are done. If $n$ is even, then $m=nd_X/2$. In this case, $n\mid m$ if and only if $d_X$ is even.

The argument so far uses only the restrictions of $f$ and $g$ to $S^1$. The analogue of \Cref{thm:divisibility} for $S^1$-spectra of $\SWF$ type is false. Consider $X=S^{\mathbb C}$ as in \Cref{ex:circle-line}. For $\lambda\in S^1$ and $u,v\in\mathbb C$, we have
\[
  \lambda(u+jv)=\lambda u+j\lambda^{-1}v.
\]
It follows that $u+jv\mapsto(u,\overline v)$ identifies $\HH$ with $\mathbb C\oplus\mathbb C$ as real $S^1$-representations. We therefore have an $S^1$-equivariant equivalence
\[
  (S^{\mathbb C})^{\wedge 2}\simeq S^\HH.
\]
Here $d_X=1$. Taking $n=2$ and $m=1$, we see that $n\nmid m$.

To prove that $d_X$ is even under the hypotheses of \Cref{thm:divisibility}, we will use the fact that $f$ and $g$ commute with the action of $j\in\Pin$. In \Cref{sec:swf-types}, all local maps and local equivalences are taken in the $\Pin$-equivariant sense.

\section{\texorpdfstring{The type invariant and the parity of $d_X$}{blah}}\label{sec:swf-types}

\subsection{\texorpdfstring{The residual $C_2$-action and the type invariant}{blah}}

In \Cref{sec:d-invariant} and \Cref{sec:duality-and-additivity}, we used only the $S^1$-action on $X$ to study $d_X$. We now use the residual $C_2$-action to define a second invariant $\varepsilon(X)\in\{0,1\}$ for $\Pin$-spectra of SWF type. Throughout this section, we write 
\[R=\pi_0^{S^1}(\KU_{S^1}/2)\cong \mathbb{F}_2[z^{\pm 1}],\qquad t=1-z.\]

We begin by analyzing the residual $\Pin/S^1\cong C_2$-action on the cohomology. By abuse of notation, we use $j$ for both the element in $\Pin$, its image in $C_2$, as well as the $C_2$-action. For a class $x\in(\KU_{S^1}/2)^k(X)$, the class $jx$ is represented by the conjugation composite
\[
  X\xrightarrow{j^{-1}}X\xrightarrow{x}\Sigma^k(\KU_{S^1}/2)\xrightarrow{j}\Sigma^k(\KU_{S^1}/2).
\]
The action is an involution since $j^2=-1\in S^1.$

On the coefficient ring $R$, this action is the automorphism $\sigma$ given by $\sigma(z)=z^{-1}$. Since $\sigma(t)=z^{-1}t$, we can extend and induce $\sigma$ to $R[1/t]$ and the quotient $J=R[1/t]/R$.

Since the multiplication on $\KU_{S^1}/2$ is in fact $\Pin$-equivariant, conjugation by $j$ preserves external products. In particular, 
\[j(ax)=j(a)j(x)=\sigma(a)j(x)\]
for $a\in R$ and $x\in (\KU_{S^1}/2)^k(X).$

In conclusion, the semi-linear $j$ action gives $(\KU_{S^1}/2)^k(X)$ the structure of a left module over the twisted group ring $R\rtimes C_2$. For every $\Pin$-equivariant stable map $f\colon X\to Y$, the pullback $f^*$ is a map of $R\rtimes C_2$-modules.

For each $k\in\mathbb Z$, let $T_X^k$ denote the $R$-torsion submodule of $(\KU_{S^1}/2)^{k}(X)$. Semilinearity implies that $j$ preserves $T_X^k$.

\begin{prop}\label[prop]{prop:loc-SES}
Let $X$ be a $\Pin$-spectrum of SWF type. The localization map of \Cref{df:map-lx} induces a short exact sequence
of $R\rtimes C_2$-modules
\begin{equation}\label{eq:key-SES}
0\longrightarrow T^0_X\longrightarrow (KU_{S^1}/2)^0(X)\xrightarrow{L_X} t^{d_X}R \longrightarrow 0,\end{equation}
where $j$ acts on $t^{d_X}R$ by the restriction of $\sigma$. 
\end{prop}

\begin{proof}
The map $L_X$ is $R$-linear. By \Cref{prop:lx-independence}, we may choose $\alpha_X$ in \eqref{eq:trivialization} using the $\Pin$-cell filtration of $X$. With our choice of $ES^1$, this gives a $\Pin$-equivariant equivalence $\widetilde E\Pin\xrightarrow{\simeq}\widetilde E\Pin\wedge X$. The localization map in \Cref{prop:localized-coefficients} commutes with $j$, so $j$ acts on the localization by $\sigma$. Since $S^0\to\widetilde E\Pin$ and $\alpha_X$ are $\Pin$-equivariant, conjugating \eqref{eq:coord} by $j$ gives
\[L_X(jx)=\sigma\bigl(L_X(x)\bigr).\] The image of $L_X$ is $t^{d_X}R$, and $L_X$ becomes an
isomorphism after inverting $t$. Conversely, the localization $L_X$ vanishes on $T^0_X$. Thus we have the desired exact short exact sequence. 
\end{proof}

Since $t^{d_X}R$ is free of rank one over $R$, the sequence \eqref{eq:key-SES} splits over $R$. We now ask whether the splitting can be chosen to commute with $j$.

\begin{df}\label[df]{def:type-P-Q} \rm
Let $X$ be a $\Pin$-spectrum of $\SWF$ type. We say that $X$ is \emph{of type} $P$ if \eqref{eq:key-SES} splits over $R\rtimes C_2$. Otherwise, we say that $X$ is \emph{of type} $Q$. Define
\[
\varepsilon(X)=
\begin{cases}
1&\text{if $X$ is of type $P$,}\\
0&\text{if $X$ is of type $Q$.}
\end{cases}
\]
\end{df}

\begin{rmk}\label[rmk]{rmk:fixed-lift} \rm
An $R$-linear section
\[s: t^{d_X}R\longrightarrow (\KU_{S^1}/2)^{0}(X)\]
is determined by the lift $x=s(t^{d_X})$. Every lift of $t^{d_X}$ determines such a section. On the generator $t^{d_X}$ we have
\[s(\sigma(t^{d_X}))=s\bigl(z^{-d_X}t^{d_X}\bigr)=z^{-d_X}x,\]
so by semilinearity $s$ commutes with $j$ if and only if
\[jx=z^{-d_X}x.\]
For $X$ of SWF type and each $k\in\mathbb Z$, define
\[F_X:(\KU_{S^1}/2)^{k}(X)\longrightarrow(\KU_{S^1}/2)^{k}(X),\qquad
 F_X(x)=z^{d_X}jx.
\]
This map preserves $T_X^k$ and is an $\F_2$-linear involution. In degree zero, \Cref{prop:loc-SES} gives $L_X(F_Xx)=z^{d_X}\sigma(L_X(x))$. In particular, $F_X$ preserves the set of lifts of $t^{d_X}$.

We call a class $x\in(\KU_{S^1}/2)^{0}(X)$ a \emph{fixed lift} of $t^{d_X}$ if
\[ L_X(x)=t^{d_X},\qquad F_X(x)=x.\]
Hence $X$ is of type $P$ if and only if $t^{d_X}$ admits a fixed lift.
\end{rmk}

\subsection{Properties of the type invariant}

\begin{lem}\label[lem]{lem:property-P-Q}
Let $X$ and $Y$ be $\Pin$-spectra of $\SWF$ type. The following statements hold.
\begin{enumerate}
\item The spectrum $P$ and the representation spheres $S^{m\HH}$, $m\in\Z$, are of type $P$.
\item If $X$ and $Y$ are of type $P$, then $X\wedge Y$ is of type $P$.
\item Let $f: X\to Y$ be a local map with $d_X=d_Y$. If $Y$ is of type $P$, then $X$ is of type $P$.
\end{enumerate}
\end{lem}

\begin{proof}
(1) By \Cref{ex:orbit}, $L_P$ is injective. The formula in \Cref{prop:spheres} shows that $L_{S^{m\HH}}$ is injective as well. In each case $L_X$ is an isomorphism of $R\rtimes C_2$-modules onto $\im(L_X)$. Its inverse is the desired section.

(2) Choose $R\rtimes C_2$-linear sections $s_X$ and $s_Y$. Consider the diagram:
\[
 \begin{tikzcd}[column sep=4.1em,row sep=2.6em]
 (\KU_{S^1}/2)^0(X)\otimes_R(\KU_{S^1}/2)^0(Y)
 \arrow[r,"\boxtimes"]\arrow[d,"L_X\otimes L_Y"']&
 (\KU_{S^1}/2)^0(X\wedge Y)\arrow[d,"L_{X\wedge Y}"]\\
 \im(L_X)\otimes_R\im(L_Y)\arrow[r,"\cong"']&
 \im(L_{X\wedge Y}) .
 \end{tikzcd}
\]
Here $j$ acts diagonally on the tensor products. The diagram commutes by \Cref{prop:external-product}. The bottom multiplication map is an isomorphism by \Cref{thm:additivity}. Its inverse followed by $s_X\otimes s_Y$ and then by $\boxtimes$ gives the desired section.

(3) By naturality, we have the following commutative diagram
\[
 \begin{tikzcd}[column sep=2.3em,row sep=2.25em]
 0\arrow[r]&T_Y^0\arrow[r]\arrow[d,"f^*"']&
 (\KU_{S^1}/2)^0(Y)\arrow[r,"L_Y"]\arrow[d,"f^*"]&
 t^{d_Y}R\arrow[r]\arrow[d,"\id"]&0\\
 0\arrow[r]&T_X^0\arrow[r]&
 (\KU_{S^1}/2)^0(X)\arrow[r,"L_X"']&t^{d_X}R\arrow[r]&0 .
 \end{tikzcd}
\]
If $s_Y$ splits the top row, then $f^*s_Y$ splits the second row.
\end{proof}

Since $d$ is invariant under local equivalences, applying \Cref{lem:property-P-Q}(3) shows that $\varepsilon$ is also invariant under local equivalences.

\begin{cor}\label[cor]{cor:same-type}
Let $X$ be a $\Pin$-spectrum of $\SWF$ type, and let $n,m\in\Z$ with $n\geq 2$. Suppose that
\[X^{\wedge n}\sim_{\mathrm{loc}} S^{m\HH}.\]
Then $X$ and $DX$ are of the same type.
\end{cor}

\begin{proof}
Since $X\wedge DX\sim_{\mathrm{loc}} S^0$, smashing the given local equivalence with $DX\wedge S^{-m\mathbb{H}}$ gives
\begin{equation}\label{eq:XvsDX}
 X^{\wedge (n-1)} \wedge S^{-m\mathbb{H}} \sim_{\mathrm{loc}} DX.
\end{equation}
If $X$ is of type $P$, \Cref{lem:property-P-Q} shows that $X^{\wedge(n-1)}\wedge S^{-m\HH}$ and therefore $DX$ are of type $P$. Conversely, if $DX$ is of type $P$, replacing $X$ by $DX$ in \ref{eq:XvsDX} shows that $X$ is of type $P$. By the dichotomy of the two types, we conclude that $X$ and $DX$ are of the same type.
\end{proof}

The last step to complete the proof of \Cref{thm:divisibility} is to show that $X$ and $DX$ are of opposite types whenever $d_X$ is odd. We will prove this in \Cref{prop:opposite-types} by studying the Tate cohomology of the involution $F_X=z^{d_X}j$.

For an involution $F$ on an $\F_2$-vector space $M$, consider the Tate cohomology
\[
  h_F(M)=\frac{\ker(1+F)}{\im(1+F)}.
\]
If we regard the involution as a $C_2$-action, then $h_F(M)\cong \widehat H^k(C_2,M)$ for every $k\in\Z$, since over $\mathbb{F}_2$, the differentials $1+F$ and $1-F$ in the Tate complex agree with each other.

\begin{lem}\label[lem]{lem:tate-invariant}
Let $X$ be a $\Pin$-spectrum of $\SWF$ type. Define
\[
 b(X)=\dim_{\F_2}h_{F_X}\bigl((\KU_{S^1}/2)^0(X)\bigr),\hspace{0.25in} c(X)=\dim_{\F_2}h_{F_X}(T_X).
\]
Then $b(X)$ and $c(X)$ are finite and
\begin{equation}\label{eq:section-difference}
 b(X)-c(X)=2\varepsilon(X)-1 .
\end{equation}
\end{lem}

\begin{proof}
By \Cref{prop:loc-SES}, $F_X$ preserves $T_X$ and acts by $z^{d_X}\sigma$ on the quotient $t^{d_X}R$. For any $p(z)\in R$, since
\[z^{d_X}\sigma\bigl(t^{d_X}p(z)\bigr)=t^{d_X}\sigma(p(z)),\]
$t^{d_X}R$ is isomorphic to $R$ as $C_2$-modules. Since $\sigma$ interchanges $z^a$ and $z^{-a}$, we have $h_\sigma(R)=\F_2\{[1]\}$. Therefore, the long exact sequence of Tate cohomology gives
\[
 \F_2\xrightarrow{\ \delta\ }h_{F_X}(T_X^0)
 \longrightarrow h_{F_X}\bigl((\KU_{S^1}/2)^0(X)\bigr)
 \longrightarrow\F_2\xrightarrow{\ \delta\ }h_{F_X}(T_X^0).
\]
For any lift $x$ of $t^{d_X}$, we have $\delta[1]=[(1+F_X)x]$. Thus $\delta[1]=0$ if and only if there exists $y \in T_X^0$ such that $x+y$ is a fixed lift, which is equivalent to $X$ being of type $P$. By exactness,
\[
 b(X)-c(X)=\dim_{\F_2}\ker(\delta)-\dim_{\F_2} \im(\delta)=\varepsilon(X)-(1-\varepsilon(X)). \qedhere
\]
\end{proof}

\begin{lem}\label[lem]{lem:torsion-duality}
Let $X$ be a $\Pin$-spectrum of $\SWF$ type. Then
\[
  \dim_{\F_2} h_{F_X}(T_X^1)=\dim_{\F_2} h_{F_{DX}}(T_{DX}^0).
\]
\end{lem}

\begin{proof}
Recall that $J=R[t^{-1}]/R$. \Cref{lem:duality-sequence} and \Cref{prop:coordinate} give
\[(\KU_{S^1}/2)^{-1}(DX)[t^{-1}]=0,\qquad T_X^1=(\KU_{S^1}/2)^{1}(X).\]
Thus \eqref{dual:sequence} yields the exact sequence
\[
  0\longrightarrow\Hom_R(T_X^1,J)\xrightarrow{\ \partial\ }(\KU_{S^1}/2)^0(DX)\longrightarrow(\KU_{S^1}/2)^0(DX)[t^{-1}].
\]
Since the kernel of the last map is $T_{DX}^0$, we obtain an isomorphism
\[
  \partial\colon\Hom_R(T_X^1,J)\xrightarrow{\ \cong\ }T_{DX}^0.
\]
Since \eqref{dual:triangle}, the multiplication $\mu$ and the coevaluation map are $G$-equivariant before restriction to $S^1$, conjugating the composite in the proof of \Cref{dual:comparison} by $j$ gives
\[
  \partial(j\varphi)=j\partial\varphi,\hspace{0.25in} (j\varphi)(x)=\sigma\bigl(\varphi(jx)\bigr),
\]
where $\sigma$ acts on $J$ by $z\mapsto z^{-1}$.

For $m\geq 1$, the quotient $R/(t^m)$ has $\Ftwo$-basis $1,t,\ldots,t^{m-1}$, since $z=1-t$ is invertible modulo $t^m$. Dividing by $t^m$ shows that every class in $J$ is represented by a polynomial in $t^{-1}$, unique up to a constant. Since
\[
  \sigma(t^{-1})=zt^{-1}=1+t^{-1},
\]
the linear map
\[
  \rho\colon J\longrightarrow\F_2,\hspace{0.25in} \bigl[p(t^{-1})\bigr]\longmapsto p(0)+p(1)
\]
is well defined and satisfies $\rho\sigma=\rho$.

Composition with $\rho$ induces an isomorphism
\[
  \Hom_R(T_X^1,J)\xrightarrow{\ \cong\ }\Hom_{\F_2}(T_X^1,\F_2).
\]
For the module $R/(t)$, this follows from
\[
  \ker(t\colon J\to J)=\Ftwo\{[t^{-1}]\},\hspace{0.3in} \rho\bigl([t^{-1}]\bigr)=1.
\]
Both functors are exact, since $J$ is injective by \Cref{lem:injectivity-of-J}. By the proof of \Cref{prop:coordinate}, $T_X^1$ is finitely generated and killed by a power of $t$. Its composition factors are therefore all isomorphic to $R/(t)$, and the claim follows by induction on length.

By \Cref{thm:duality}, $d_{DX}=-d_X$. Hence
\[
 \begin{aligned}
 \rho\bigl((z^{-d_X}j\varphi)(x)\bigr)
 &=\rho\bigl(z^{-d_X}\sigma(\varphi(jx))\bigr)\\
 &=\rho\bigl(\sigma(\varphi(z^{d_X}jx))\bigr)
 =\rho\bigl(\varphi(F_Xx)\bigr).
 \end{aligned}
\]
Thus the isomorphism $\partial\varphi\mapsto\rho\circ\varphi$ identifies $1+F_{DX}$ with the transpose of $1+F_X$. Since duality over $\F_2$ is exact, passing to homology gives
\[
 h_{F_{DX}}(T_{DX}^0)\cong\Hom_{\F_2}\bigl(h_{F_X}(T_X^1),\F_2\bigr).
\]
The lemma follows by taking the dimensions over $\mathbb{F}_2$.
\end{proof}

\subsection{\texorpdfstring{Parity of $d_X$ and the proof of \Cref{thm:divisibility}}{blah}}

We now state \Cref{lem:odd-parity} which identifies $b(X)$ with $c(DX)$ when the $d$-invariant is odd. We will temporarily assume this result, and postpone the proof to \Cref{sec:parity}. Then, we will establish a contradiction through comparing the following \Cref{prop:opposite-types} with \Cref{cor:same-type}, and hence give a proof of \Cref{thm:divisibility}.

\begin{lem}[\Cref{thm:odd-character-parity} below]\label[lem]{lem:odd-parity}
Let $X$ be a finite genuine $\Pin$-spectrum and let $a$ be an odd integer. For $F=z^aj$, there is a natural isomorphism of $\Ftwo$-vector spaces
\[h_F((\KU_{S^1}/2)^0(X))\cong h_F((\KU_{S^1}/2)^1(X)).\] 
\end{lem}

\begin{prop}\label[prop]{prop:opposite-types}
Let $X$ be a $\Pin$-spectrum of $\SWF$ type. If $d_X$ is odd, then
\[\varepsilon(X)+\varepsilon(DX)=1.\]
In other words, exactly one of $X$ and $DX$ is of type $P$.
\end{prop}

\begin{proof}
Take $a=d_X$ in \Cref{lem:odd-parity}. By \Cref{prop:coordinate}, we have $(\KU_{S^1}/2)^1(X)=T_X^1$. We obtain
\[
  \begin{array}{@{}r@{\;}c@{\;}l@{}}
    b(X)&=&\dim_{\Ftwo}h_{F_X}\bigl((\KU_{S^1}/2)^0(X)\bigr)\\[2pt]
    &{=}&\dim_{\Ftwo}h_{F_X}\bigl((\KU_{S^1}/2)^1(X)\bigr)\\
    &=&\dim_{\Ftwo}h_{F_X}(T_X^1)\\[2pt]
    &{=}&\dim_{\Ftwo}h_{F_{DX}}(T_{DX}^0)\\
    &=&c(DX).
  \end{array}
\]
where the second equation comes from \Cref{lem:odd-parity} while the fourth equation comes from \Cref{lem:torsion-duality}. 

Since $d_{DX}=-d_X$ is also odd, applying the same argument to $DX$ and using $D^2X\simeq X$, we obtain $b(DX)=c(X)$. Now by \Cref{lem:tate-invariant}, we have
\[
  \begin{aligned}
    2\varepsilon(X)-1&=b(X)-c(X)\\
    &=c(DX)-b(DX)\\
    &=1-2\varepsilon(DX).
  \end{aligned}
\]
It follows that $\varepsilon(X)+\varepsilon(DX)=1$.
\end{proof}

\begin{rmk}\label[rmk]{rmk:Q-type} \rm
The spectrum $Q$ in \Cref{ex:torus} is of type $Q$. Since $P$ is of type $P$ and $d_P=1$, \Cref{prop:opposite-types} implies that $DP$ is of type $Q$. Since
\[
  S^{-\HH}\wedge Q\simeq DP,
\]
if $Q$ were of type $P$, then \Cref{lem:property-P-Q} would imply that $DP$ is of type $P$, a contradiction.
\end{rmk}

\begin{proof}[Proof of \Cref{thm:divisibility}]
Suppose that $X^{\wedge n}\sim_{\mathrm{loc}}S^{m\HH}$. By \Cref{cor:same-type}, $X$ and $DX$ are of the same type. If $d_X$ were odd, this would contradict \Cref{prop:opposite-types}. Therefore $d_X$ is even. Then \eqref{dual:exponents} implies $n$ divides $m$, as desired.
\end{proof}

\section{Odd-character parity}\label{sec:parity}

In this section, we prove the odd-character parity theorem (\Cref{thm:odd-character-parity}), the remaining ingredient in the proof of \Cref{thm:divisibility}. In the proof of \Cref{prop:opposite-types}, we used this theorem to compare the Tate cohomology of $F_X=z^{d_X}j$ on the degree-zero and degree-one $(\KU_{S^1}/2)$-cohomology of $X$ when $d_X$ is odd. More generally, we will prove this comparison for the involution $z^aj$, where $X$ is any finite genuine $\Pin$-spectrum and $a$ is any odd integer.

Let $T=S^1$ be the circle of unit complex numbers in the quaternions. Recall that
\[
  G=\Pin=T\cup jT
\]
with $j^2=-1$ and $juj^{-1}=u^{-1}$ for all $u\in T$.

For a finite genuine $\Pin$-spectrum $X$ and $k\in\Z$, let
\[
  M^k=(\KU_T/2)^k(X)=[X,\Sigma^k(\KU_T/2)]^T.
\]

Each $M^k$ is a module over $(\KU_T/2)^0(S^0)\cong\Ftwo[z^{\pm1}]$. Note that $j$ acts on $M^k$ by conjugation $f\mapsto jfj^{-1}$. Its square is the identity because $j^2\in T$. Since $j(zx)=z^{-1}j(x)$, $F=z^aj$ is an involution for every integer $a$.

As in \Cref{sec:swf-types}, we write $h_F(M^k)$ for the Tate cohomology of this involution. If $X$ is of $\SWF$ type and $a=d_X$, then $F=F_X$.

\begin{thm}[Odd-character parity]\label{thm:odd-character-parity}
Let $X$ be a finite genuine $\Pin$-spectrum and let $a$ be an odd integer. For $F=z^aj$, there is a natural isomorphism of $\Ftwo$-vector spaces
\[
  h_F(M^0)\cong h_F(M^1).
\]
\end{thm}
Note the Bott periodicity theorem implies that $M^k\cong M^{k+2}$. Hence \Cref{thm:odd-character-parity} can be viewed as an enhanced Bott periodicity theorem for the $K$-theoretic Tate cohomology $h_{F}(M^k)$.

Let $N=1+F$ be the norm map on each $M^k$. Our main strategy is to construct two exact sequences of $\Ftwo$-vector spaces, with the same middle term $U$,
\begin{align}
  M^0\xrightarrow{N}M^0\xrightarrow{\iota_a}&\ U \xrightarrow{e_a}M^1\xrightarrow{N}M^1, \label{eq:oc-cell}\\
  M^1\xrightarrow{N}M^1\xrightarrow{p_a}&\ U \xrightarrow{\partial_a}M^0\xrightarrow{N}M^0, \label{eq:oc-thom}
\end{align}
such that
\begin{equation}\label{eq:oc-composites}
  e_a p_a=N\hspace{1em}\text{on }M^1,\hspace{1.75em} \partial_a\iota_a=N\hspace{1em}\text{on }M^0 .
\end{equation}

By exactness of \eqref{eq:oc-cell}, $e_a$ maps $U$ onto $\ker(N)$ in $M^1$ with kernel $\im(\iota_a)$. Since $e_ap_a=N$, the preimage of $\im(N)$ under $e_a$ is exactly $\im(\iota_a)+\im(p_a)$. Applying the same argument to \eqref{eq:oc-thom} and $\partial_a\iota_a=N$, we obtain the natural isomorphisms
\begin{equation}\label{eq:oc-quotient}
  h_F(M^1)\ \xleftarrow[\cong]{\,e_a\,}\ \frac{U}{\im(\iota_a)+\im(p_a)} \ \xrightarrow[\cong]{\,\partial_a\,}\ h_F(M^0).
\end{equation}
\Cref{thm:odd-character-parity} will follow once we construct the exact sequences \eqref{eq:oc-cell} and \eqref{eq:oc-thom} and prove the equalities \eqref{eq:oc-composites}.

\subsection{The auxiliary group and the eigenbundle splitting}\label{subsec:oc-setup}
Let $\widehat T$ be a copy of $S^1$ and let $C_4=\langle c\rangle$ be cyclic of order four. Let
\[
  H=\widehat T\rtimes C_4
\]
with relation $csc^{-1}=s^{-1}$ for all $s\in\widehat T$.

Define a group homomorphism $q\colon H\to G$ and a one-dimensional complex representation $\chi$ of $H$ by
\[
  q(sc^k)=s^2j^k,\hspace{1.75em} \chi(sc^k)=i^k .
\]
Then $H$ acts naturally on the unit circle $S(\chi)$ through $\chi$, and on any $G$-spectrum through $q$. In addition, the restriction $q|_{\widehat T}\colon\widehat T\to T$ is the double cover $s\mapsto s^2$.

We will use complex vector bundles to construct a splitting in equivariant $K$-theory before considering its mod-2 reduction. Applying $\operatorname{Map}(-,\KU_\Gamma)$ to the cofiber sequence $S^1\xrightarrow{2}S^1\to\mathbb{RP}^2$ gives the equivalence
\[
  \operatorname{Map}(\mathbb{RP}^2,\KU_\Gamma)\simeq\Sigma^{-2}(\KU_\Gamma/2).
\]
For a $\Gamma$-spectrum $Z$, adjunction and Bott periodicity give
\[
  (\KU_\Gamma/2)^k(Z)\cong\KU_\Gamma^k(Z\wedge\mathbb{RP}^2).
\]

For $Y$ a finite $G$-CW complex, the group $(\KU_H/2)^k(Y)$ splits naturally into positive and negative components. In fact, consider the element $\eta=-1\in\widehat T\subset H$. Since $q(\eta)=1$, $Y$ is $\eta$-fixed pointwise. The element $\eta$ acts on each fiber of any $H$-equivariant complex vector bundle $E$ over $Y$. Since $\eta^2=1$ and $\eta$ commutes with all elements in $H$, we have
\[
  E=E_+\oplus E_-
\]
with
\[
  (E_\pm)_y=\{v\in E_y\mid\eta v=\pm v\}.
\]

The signs refer to the eigenbundles of $E$ before reduction modulo two. Apply the projections $E\mapsto E_\pm$ to bundles over $Y\wedge\mathbb{RP}^2$ and its suspension. Then we get the splitting
\[
  (\KU_H/2)^k(Y)=(\KU_H/2)^k(Y)_+\oplus(\KU_H/2)^k(Y)_- .
\]
Since the projections commute with pullback and suspension, the long exact sequence of any finite $\eta$-fixed $H$-CW pair splits as well. The same argument works after replacing $H$ by $\widehat{T}$, or after smashing $Y$ with a $\widehat T$-fixed $H$-space. 

By equivariant Bott periodicity, this splitting and the bundle constructions below extend naturally to finite $G$-spectra $X$.\footnote{Complex suspensions suffice since \(V\oplus V\) is complex for every real \(G\)-representation \(V\) \cite[Chapter~XII, Lemma~7.2 and Proposition~7.3]{May}. The Thom class of a complex \(G\)-representation lies in the positive summand after pullback along \(q\). Multiplication by this class preserves the splitting and commutes with induction by the projection formula. The remaining compatibilities follow by naturality.}

For example, let \(X=S^0\) and let \(\lambda\) be the character of \(\widehat T\) given by \(\lambda(s)=s\). Then
\[
  (\KU_T/2)^0(S^0)=\Ftwo[z^{\pm1}],\hspace{1.75em} (\KU_{\widehat T}/2)^0(S^0)=\Ftwo[\lambda^{\pm1}].
\]
Pullback along $q|_{\widehat T}\colon\widehat T\to T$ sends $z$ to $\lambda^2$, since $\bigl((q|_{\widehat T})^*z\bigr)(s)=z(s^2)=s^2$. As $\eta$ acts on the complex line $\lambda^k$ by $(-1)^k$, the even and odd powers of $\lambda$ span the positive and negative components, respectively. We have
\[
  (\KU_{\widehat T}/2)^0(S^0) =\underbrace{\Ftwo[\lambda^{\pm 2}]}_{(\KU_{\widehat T}/2)^0(S^0)_+} \oplus \underbrace{\lambda^a\Ftwo[\lambda^{\pm 2}]}_{(\KU_{\widehat T}/2)^0(S^0)_-}
\]
for any odd $a$. In particular, the positive component is precisely the image of $(q|_{\widehat T})^*$.

\subsection{The two involutions}\label{subsec:oc-involutions}
For a finite $G$-spectrum $X$, let
\[
  A^k=(\KU_{\widehat T}/2)^k(X)_-,\hspace{1em} B^k=(\KU_H/2)^k(X)_-,\hspace{1em} U=(\KU_H/2)^1(X\wedge S(\chi)_+)_- .
\]

There are natural involutions on $A^k$ and $B^k$.

On $A^k$ we use transport by $c$. Recall that $c$ is the generator of $C_4$ in $H=\widehat T\rtimes C_4$. For a $\widehat T$-bundle $D$ over a $G$-space, the fiber of $c_*D$ at $x$ is $D_{c^{-1}x}$, with any $s\in\widehat T$ acting by $c^{-1}sc=s^{-1}$. This preserves the negative summand since $c\eta=\eta c$. Applying $c_*$ twice gives $(c_*^2D)_x=D_{c^{-2}x}$ with the original $\widehat T$-action since $c^2$ commutes with all elements in $\widehat T$. As $q(i)=q(c^2)=-1$, the action of $i\in\widehat T$ identifies $D_{c^{-2}x}$ with $D_x$. Thus $c_*^2=1$ on $A^k$.

On $B^k$ we use multiplication by $\chi^{-1}$, which preserves the negative summand since $\chi(\eta)=1$. To see why it acts as an involution, consider the generator $\kappa=ic^2$ of $\ker q$, where $i\in\widehat T$. We have
\[
  \kappa^2=\eta,\hspace{1.75em} c\kappa c^{-1}=\kappa^{-1},\hspace{1.75em} \chi(\kappa)=-1 .
\]
Let $D$ be an $H$-bundle in the negative summand over a $G$-space. Since $\kappa$ acts fiberwise and $\eta$ acts by $-1$, we have $\kappa^2=-1$ and hence $c\kappa=-\kappa c$ on $D$. It follows that the bundle isomorphism
\[
  D\longrightarrow D\otimes\chi^{-2},\hspace{1.75em} v\longmapsto\kappa v\otimes 1
\]
is $H$-equivariant. Note that $\kappa$ commutes with $\widehat T$, and the sign in $c\kappa=-\kappa c$ is canceled by $\chi^{-2}(c)=-1$. Thus multiplication by $\chi^{-2}$ is the identity on $B^k$.

\begin{lem}\label{lem:oc-isomorphisms}
For odd $a$, there are natural isomorphisms of $\Ftwo$-vector spaces with involution
\[
  (B^k,\chi^{-1})\ \xrightarrow[\cong]{\ \gamma\ }\ (A^k,c_*)\ \xleftarrow[\cong]{\ \beta_a\ }\ (M^k,F)
\]
with $F=z^aj$. Moreover, $\gamma$ does not depend on $a$.
\end{lem}

\begin{proof}
We first construct $\gamma$. For an $H$-bundle $D$ as above, since $\kappa^2=-1$ on $D$, $D$ can be decomposed into eigenbundles $D_i$ and $D_{-i}$. They are $\widehat T$-bundles since $\kappa$ commutes with elements in $\widehat T$, and $c$ interchanges them since $c\kappa c^{-1}=\kappa^{-1}$. Thus
\begin{equation}\label{eq:oc-gamma}
  \operatorname{Res}_{\widehat T}^H D =D_i\oplus D_{-i}\cong D_i\oplus c_*D_i .
\end{equation}

In fact, $D_i$ determines $D$ as an $H$-bundle. Given a $\widehat T$-bundle $E$ in the negative summand, extend it to $H_0=\langle\widehat T,\kappa\rangle$ by letting $\kappa$ act by $i$ (this is possible since $\kappa^2=\eta$). The induced bundle $\operatorname{Ind}_{H_0}^H E$ has two summands, indexed by the cosets of $1$ and $c$, on which $\kappa$ acts by $i$ and $-i$, respectively. The $i$-eigenbundle is therefore $E$. Conversely, starting with $E=D_i$, the action of $H$ identifies the induced bundle with $D$ by \eqref{eq:oc-gamma}.

Thus $D\mapsto D_i$ induces a natural isomorphism $\gamma\colon B^k\to A^k$. Tensoring by $\chi^{-1}$ exchanges $D_i$ and $D_{-i}$ since $\chi^{-1}(\kappa)=-1$, and leaves their $\widehat T$-actions unchanged since $\chi|_{\widehat T}=1$. It follows that
\begin{equation}\label{eq:oc-chi}
  \gamma(\chi^{-1}v)=c_*\gamma(v)\hspace{1.75em}(\forall v\in B^k).
\end{equation}

We next construct $\beta_a$. Note that pullback along $q|_{\widehat T}$ identifies $T$-bundles over a $G$-space with $\widehat T$-bundles on which $\eta$ acts trivially. In the formulas for $\beta_a$, we write $q^*$ for $(q|_{\widehat T})^*$.

Given any $\widehat T$-bundle $E$ on which $\eta$ acts trivially, we can define a $T$-action on $E$ by letting $u\in T$ act as either of its two square roots in $\widehat T$. This is well defined since the two square roots differ by $\eta$, which acts trivially on $E$. The resulting $T$-action is the unique one whose pullback along $q|_{\widehat T}$ recovers the original $\widehat T$-action.

Since $\lambda(-1)=-1$, tensoring by $\lambda^{-a}$ exchanges the two summands precisely when $a$ is odd. For each such $a$ we obtain a natural isomorphism
\begin{equation}\label{eq:oc-beta}
  \beta_a\colon M^k\xrightarrow{\ \cong\ }A^k,\hspace{1.75em} x\longmapsto\lambda^{-a}q^*x .
\end{equation}

Since $q(c)=j$, $c$ inverts $\lambda$, and $q^*z=\lambda^2$, we have
\begin{equation}\label{eq:oc-intertwine}
  c_*\beta_a(x)=\lambda^a q^*(jx) =\lambda^{-a}q^*(z^ajx)=\beta_a(Fx).
\end{equation}
In other words, transport by $c$ corresponds exactly to $F$.

In addition, replacing $a$ by $a+2r$ changes the identification by $\beta_{a+2r}(x)=\beta_a(z^{-r}x)$.
\end{proof}

We now construct two exact sequences relating $A^k$ and $U$ which are independent of $a$. The identification $\beta_a$ will then yield  \eqref{eq:oc-cell} and \eqref{eq:oc-thom}.

\subsection{The cellular sequence}\label{subsec:oc-cell}
Give $S(\chi)$ the vertices $\mathcal V=\{1,i,-1,-i\}$, and let $\mathcal A$ be the open counterclockwise arc from $1$ to $i$. There is one orbit of vertices and one orbit of open edges, both with stabilizer $\widehat T=\ker\chi$. We use $1$ and $\mathcal A$ as representatives.

Smash $X$ with the cofiber sequence $\mathcal V_+\rightarrow S(\chi)_+\rightarrow S(\chi)/\mathcal{V}$ and take the $(\KU_H/2)$-cohomology. Notice that
\[
  (\KU_H/2)^k(X\wedge\mathcal V_+)_-\cong A^k,\hspace{1.75em} (\KU_H/2)^{k+1}(X\wedge(S(\chi)/\mathcal V))_-\cong A^k
\]
since $\mathcal{V}\simeq H/\widehat T$ and $S(\chi)/\mathcal{V}\simeq\Sigma(H/\widehat T)_+$.

The connecting map $A^k\to A^k$ is the difference of the endpoint restrictions on the closed arc $\overline{\mathcal A}$. If the value at $1$ is $v$, equivariance forces the value at $i$ to be $c_*v$. Thus the connecting map is $1+c_*$ over $\Ftwo$.

Now we obtain the exact sequence
\begin{equation}\label{eq:oc-A-cell}
  A^0\xrightarrow{1+c_*} A^0\xrightarrow{\iota} U \xrightarrow{e} A^1\xrightarrow{1+c_*} A^1 .
\end{equation}
Here the map $e$ is restriction to the vertex $1$. \(\iota\) is induced by the quotient map
\[
X\wedge S(\chi)_+\longrightarrow X\wedge(S(\chi)/\mathcal V).
\]

\subsection{The Thom sequence}\label{subsec:oc-thom}
Now regard $S(\chi)$ as the boundary of the unit disk $D(\chi)$. The cofiber sequence $S(\chi)_+\rightarrow D(\chi)_+\rightarrow D(\chi)/S(\chi)$ is equivalent to $S(\chi)_+\rightarrow S^0\rightarrow S^\chi$. Smashing with $X$ and applying $(\KU_H/2)$-cohomology gives the exact sequence
\[
  (\KU_H/2)^1(X\wedge S^\chi)_-\longrightarrow B^1 \xrightarrow{p_H}U\xrightarrow{\delta_H}(\KU_H/2)^2(X\wedge S^\chi)_- \longrightarrow B^2 .
\]
Here $p_H$ is pullback along the projection to $X$, and the two unlabeled arrows are restrictions to the zero section.

By the equivariant Thom isomorphism \cite[Proposition~3.2]{Segal}, multiplication by the reduction modulo two $\tau_\chi$ of the Thom class of $\chi$ identifies $B^k$ with $(\KU_H/2)^k(X\wedge S^\chi)_-$. In fact, the complex representing $\tau_\chi$ at a vector $v\in\chi$ is $\chi^{-1}\to\mathbb C,\ \ell\mapsto\ell(v)$. Both terms have trivial $\eta$-action, so multiplication by $\tau_\chi$ preserves the negative summand. At the origin the differential vanishes, and the class restricts to $1-\chi^{-1}$.

Let $\partial_H$ be $\delta_H$ followed by the inverse Thom isomorphism and Bott periodicity. The sequence becomes
\begin{equation}\label{eq:oc-euler}
  B^1\xrightarrow{1-\chi^{-1}}B^1\xrightarrow{p_H} U \xrightarrow{\partial_H}B^0\xrightarrow{1-\chi^{-1}}B^0 .
\end{equation}
By \eqref{eq:oc-chi}, $\gamma$ carries multiplication by $1-\chi^{-1}$ to $1+c_*$. With $p=p_H\gamma^{-1}$ and $\partial=\gamma\partial_H$, we obtain
\begin{equation}\label{eq:oc-A-thom}
  A^1\xrightarrow{1+c_*} A^1\xrightarrow{p} U \xrightarrow{\partial} A^0\xrightarrow{1+c_*} A^0 .
\end{equation}

\subsection{Comparison of the sequences and proof of Theorem~\ref{thm:odd-character-parity}}\label{subsec:oc-end}
We need to first study the inner maps inside the two exact sequences involving $A^k$ and $U$.

\begin{lem}\label{lem:oc-comparison}
For the maps in \eqref{eq:oc-A-cell} and \eqref{eq:oc-A-thom},
\[
  ep=1+c_*\hspace{1em}\text{on }A^1,\hspace{1.75em} \partial\iota=1+c_*\hspace{1em}\text{on }A^0 .
\]
\end{lem}

\begin{proof}
Pulling back to $X\wedge S(\chi)_+$ and then evaluating at $1$ restricts the group action to the stabilizer of $1$. By \eqref{eq:oc-gamma},
\[
  ep_H=\operatorname{Res}_{\widehat T}^H=(1+c_*)\gamma .
\]
Composing with $\gamma^{-1}$ gives the first identity.

Since $\partial=\gamma\partial_H$, we first show that $\partial_H\iota=\operatorname{Ind}_{\widehat T}^H$. The idea is to suspend $v\in A^0$ on just one edge and compute the boundary before inducing to $H$.

For the rest of this proof, write $\operatorname{Ind}=\operatorname{Ind}_{\widehat T}^H$. Recall that for a $\widehat T$-bundle $E$ over an $H$-space $Y$, the induced $H$-bundle is given by
\[
  (\operatorname{Ind}E)_y =\bigoplus_{k=0}^3 E_{c^{-k}y}.
\]
Here $s\in\widehat T$ acts on the $k$-th summand by $c^{-k}sc^k$, and $c$ sends the $k$-th summand over $y$ to the $(k+1)$-st summand over $cy$, with indices taken modulo four.

Note that induction preserves the negative component. Moreover, induction commutes with pullback along $H$-equivariant maps and with suspension.

Define $\partial_{\widehat T}$ in the same way as $\partial_H$ in Subsection~\ref{subsec:oc-thom}, replacing $H$ by $\widehat T$ throughout. Consider the following diagram:
\[
\begin{array}{ccccc}
  A^0 &\xrightarrow{\ s\ }& (\KU_{\widehat T}/2)^1(X\wedge S(\chi)_+)_- &\xrightarrow{\ \partial_{\widehat T}\ }& A^0\\
  \big\Vert && \big\downarrow\rlap{$\scriptstyle\,\operatorname{Ind}$} && \big\downarrow\rlap{$\scriptstyle\,\operatorname{Ind}$}\\
  A^0 &\xrightarrow{\ \iota\ }& U &\xrightarrow{\ \partial_H\ }& B^0 .
\end{array}
\]

For any $v\in A^0$, $s(v)$ is the pullback of the suspension of $v$ along the collapse $S(\chi)_+\to S(\chi)/(S(\chi)\setminus\mathcal A)\cong S^1$. The collapse has degree one, so $s(v)$ is the product of $v$ with a reduced circle generator. As the disk $D(\chi)$ is $\widehat T$-fixed, that generator is then sent to the Bott class up to sign. Thus $\partial_{\widehat T}s(v)=v$ since we are working over $\Ftwo$.

\noindent\emph{The left square.} We want to show that
\[
  \operatorname{Ind}(s(v))=\iota(v).
\]
We first compare these two classes relative to the vertices $\mathcal V$.

Notice that $S(\chi)/\mathcal V$ is a wedge of four circles corresponding to the four edges
\[
  \mathcal A,\hspace{1em} c\mathcal A,\hspace{1em} c^2\mathcal A,\hspace{1em} c^3\mathcal A.
\]
Under this decomposition, the relative $\widehat T$-class defining $s(v)$ is
\[
  u=(\Sigma v,0,0,0).
\]
We have
\[
  \operatorname{Res}_{\widehat T}^H\operatorname{Ind}(u) =u+c_*u+c_*^2u+c_*^3u.
\]
We have $c_*^2=1$, and the action of $c_*$ on relative classes also permutes the four circles. Since $c$ acts on $S(\chi)$ by multiplication by $i$, we get
\[\begin{aligned}
  u&=(\Sigma v,0,0,0),\\
  c_*u&=(0,\Sigma c_*v,0,0),\\
  c_*^2u&=(0,0,\Sigma v,0),\\
  c_*^3u&=(0,0,0,\Sigma c_*v).
\end{aligned}\]
In particular, the restriction of $\operatorname{Ind}(u)$ to the first circle is $\Sigma v$.

As discussed in ~\Cref{subsec:oc-cell}, there is an isomorphism 
\[(\KU_H/2)^1(X\wedge(S(\chi)/\mathcal V))_- \xrightarrow{\cong} (\KU_{\widehat T}/2)^1(X\wedge S^1)_-\]
obtained by restricting to the first circle.  Therefore $\operatorname{Ind}(u)$ is the relative $H$-class defining $\iota(v)$.

orgetting the relative condition means that we are pulling back along the $H$-map $S(\chi)_+\longrightarrow S(\chi)/\mathcal V$. Since induction commutes with this pullback, we have  
\[\operatorname{Ind}(s(v))=\iota(v).\]

\noindent\emph{The right square.} Let
\[y\in(\KU_{\widehat T}/2)^1(X\wedge S(\chi)_+)_-\]
and let $x=\partial_{\widehat T}y$. We want to show that
\[\partial_H(\operatorname{Ind}y)=\operatorname{Ind}x.\]
Recall that both $\partial_{\widehat T}$ and $\partial_H$ are obtained by composing a connecting map with the inverse Thom isomorphism and Bott periodicity. We check that induction commutes with each of these maps.

First, consider the connecting maps $\delta_{\widehat T}$ and $\delta_H$ for $\widehat T$ and $H$, respectively. Both are obtained by suspension followed by pullback along the last map in the cofiber sequence
\[
\begin{aligned}
  X\wedge S(\chi)_+ \longrightarrow X\wedge D(\chi)_+ \longrightarrow X\wedge S^\chi \longrightarrow\Sigma(X\wedge S(\chi)_+).
\end{aligned}
\]
Since this map is $H$-equivariant and induction commutes with suspension and pullback, we have
\[
  \delta_H(\operatorname{Ind}y) =\operatorname{Ind}(\delta_{\widehat T}y).
\]
Next, we show that induction commutes with the Thom isomorphism. More precisely, we claim that
\[
  \operatorname{Ind}\bigl( (\operatorname{Res}_{\widehat T}^H\tau_\chi)x \bigr) =\tau_\chi\operatorname{Ind}(x).
\]
Let $C$ denote the complex representing the Thom class $\tau_\chi$. As in Subsection~\ref{subsec:oc-setup}, it suffices to verify this identity for a $\widehat T$-bundle $E$.

At a point $(p,r)$, where $p$ belongs to the base space of $E$ and $r\in D(\chi)$, the two sides are given respectively by
\[
  \bigoplus_{k=0}^3 \left(E_{c^{-k}p}\otimes C_{c^{-k}r}\right) \hspace{1.75em}\text{and}\hspace{1.75em} \bigoplus_{k=0}^3 \left(E_{c^{-k}p}\otimes C_r\right).
\]
Since $C$ is $H$-equivariant, we have an isomorphism on each summand
\[
\begin{aligned}
  E_{c^{-k}p}\otimes C_{c^{-k}r} &\longrightarrow E_{c^{-k}p}\otimes C_r,\\
  v\otimes w&\longmapsto v\otimes c^kw.
\end{aligned}
\]
Together these give an $H$-equivariant isomorphism between the two sides, proving the claim.

The same argument applies to the ordinary Bott class. Hence induction also commutes with Bott periodicity.

Identifying degrees two and zero by Bott periodicity, we now have
\[
\begin{aligned}
  \delta_H(\operatorname{Ind}y) =\operatorname{Ind}(\delta_{\widehat T}y) =\operatorname{Ind}\bigl( (\operatorname{Res}_{\widehat T}^H\tau_\chi)x \bigr) =\tau_\chi\operatorname{Ind}(x).
\end{aligned}
\]
Applying the inverse Thom isomorphism gives
\[
  \partial_H(\operatorname{Ind}y) =\operatorname{Ind}(x),
\]
as desired.

Following the two paths around the diagram gives
\[
  \partial_H\iota(v) =\partial_H\bigl(\operatorname{Ind}(s(v))\bigr) =\operatorname{Ind}\bigl(\partial_{\widehat T}s(v)\bigr) =\operatorname{Ind}(v).
\]

It remains to show that $\gamma\operatorname{Ind}=1+c_*$. Recall that for an $H$-bundle $D$ in the negative summand, $\gamma(D)=D_i$, where
\[
  (D_i)_x=\{v\in D_x\mid \kappa v=iv\}.
\]
Let $E$ be a $\widehat T$-bundle in the negative summand. The four summands of $\operatorname{Ind}E$ can be written as $E,c_*E,c_*^2E,c_*^3E$. Since $\kappa=ic^2$, it interchanges $E$ and $c_*^2E$, and also interchanges $c_*E$ and $c_*^3E$.

Write a vector in a fiber of $\operatorname{Ind}E$ as $v+w$, where $v$ belongs to the first two summands and $w$ belongs to the last two. Then
\[
  \kappa(v+w)=i(v+w) \hspace{1em}\Longleftrightarrow\hspace{1em}
\begin{cases}
  \kappa v=iw,\\
  \kappa w=iv.
\end{cases}
\]
Since $\kappa^2=-1$ on the fibers, these two equations are equivalent to the single equation
\[
  w=-i\kappa v.
\]
Note that $v$ can be chosen arbitrarily, and $w$ is uniquely determined by $v$.

In other words, projection onto the first two summands gives a $\widehat T$-equivariant isomorphism
\[
  (\operatorname{Ind}E)_i\cong E\oplus c_*E,
\]
with inverse $v\mapsto v-i\kappa v$. Therefore, we have
\[
  \partial\iota=\gamma\operatorname{Ind}=1+c_*.
\]

\end{proof}

\begin{proof}[Proof of Theorem~\ref{thm:odd-character-parity}]
Fix an odd integer $a$. Use $\beta_a$ from \eqref{eq:oc-beta} to identify $M^k$ with $A^k$ in both \eqref{eq:oc-A-cell} and \eqref{eq:oc-A-thom}. The maps adjacent to $U$ are then
\[
  \iota_a=\iota\beta_a,\hspace{1.75em} e_a=\beta_a^{-1}e,\hspace{1.75em} p_a=p\beta_a,\hspace{1.75em} \partial_a=\beta_a^{-1}\partial .
\]
By \eqref{eq:oc-intertwine}, $\beta_a^{-1}(1+c_*)\beta_a=1+F=N$. Thus \eqref{eq:oc-A-cell} and \eqref{eq:oc-A-thom} transfer exactly into \eqref{eq:oc-cell} and \eqref{eq:oc-thom}. Conjugating the two identities of Lemma~\ref{lem:oc-comparison} by the same $\beta_a$ gives \eqref{eq:oc-composites}.

The common quotient in \eqref{eq:oc-quotient} now gives the desired isomorphism. Explicitly, for $x\in M^0$ with $Nx=0$, choose $v\in U$ with $\partial_a v=x$. The isomorphism sends $[x]$ to $[e_a v]$.
\end{proof}

\bibliographystyle{alpha}
\bibliography{References}

\end{document}